\documentclass[a4paper]{article}
\usepackage{amsthm,amsmath,amssymb,bbm,ulem}
\usepackage{color}
\newtheorem{teor}{Theorem}[section]
\newtheorem{defin}[teor]{Definition}
\newtheorem{lemm}[teor]{Lemma}
\newtheorem{osse}[teor]{Remark}
\newtheorem{prop}[teor]{Proposition}
\newtheorem{defi}[teor]{Definition}
\newtheorem{coro}[teor]{Corollary}
\newtheorem{prob}[teor]{Problem}
\newtheorem{assu}[teor]{Assumption}

\newcommand{\bele}{\begin{lemm}\begin{sl}}
\newcommand{\enle}{\end{sl}\end{lemm}}
\newcommand{\bedef}{\begin{defi}\begin{sl}}
\newcommand{\eddef}{\end{sl}\end{defi}}
\newcommand{\bete}{\begin{teor}\begin{sl}}
\newcommand{\ente}{\end{sl}\end{teor}}
\newcommand{\beos}{\begin{osse}\begin{rm}}
\newcommand{\eddos}{\end{rm}\end{osse}}
\newcommand{\beas}{\begin{assu}\begin{rm}}
\newcommand{\eddas}{\end{rm}\end{assu}}
\newcommand{\bepr}{\begin{prop}\begin{sl}}
\newcommand{\empr}{\end{sl}\end{prop}}
\newcommand{\bepro}{\begin{prob}\begin{rm}}
\newcommand{\empro}{\end{rm}\end{prob}}
\newcommand{\bede}{\begin{defin}\begin{sl}}
\newcommand{\edde}{\end{sl}\end{defin}}
\newcommand{\beco}{\begin{coro}\begin{sl}}
\newcommand{\enco}{\end{sl}\end{coro}}

\newcommand{\quext}{\quad\text}

\newcommand{\de}{\partial}

\newcommand{\RR}{\mathbb{R}}

\newcommand{\NN}{\mathbb{N}}

\newcommand{\beeq}[1]{\begin{equation}\label{#1}}
\newcommand{\eddeq}{\end{equation}}

\newcommand{\beeqa}[1]{\begin{eqnarray}\label{#1}}
\newcommand{\eddeqa}{\end{eqnarray}}

\newcommand{\beal}[1]{\begin{align}\label{#1}}
\newcommand{\eddal}{\end{align}}

\newcommand{\bespl}[1]{\begin{split}\label{#1}}
\newcommand{\edspl}{\end{split}}

\newcommand{\bega}[1]{\begin{gather}\label{#1}}
\newcommand{\edga}{\end{gather}}

\newcommand{\beeqax}{\begin{eqnarray*}}
\newcommand{\eddeqax}{\end{eqnarray*}}

\def\qed{\ifmmode % if math mode, assume display: omit penalty etc.
  \else \leavevmode\unskip\penalty9999 \hbox{}\nobreak\hfill
  \fi
  \quad\hbox{\hskip.5em\vrule width.4em height.6em depth.05em\hskip.1em}}
\def\endproofsym{\qed}

\def\endnobox{\def\endproofsym{}\end{proof}\def\endproofsym{\qed}}

\newcommand{\no}{\nonumber}

\newcommand{\beeqao}{\begin{eqnarray}\no}
\newcommand{\bealo}{\begin{align}\no}
\newcommand{\besplo}{\begin{split}\no}
\newcommand{\begao}{\begin{gather}\no}

\newcommand{\duav}[1]{\langle{#1}\rangle}

\newcommand{\io}{\int_\Omega}

\newcommand{\OO}{_{\Omega}}
\newcommand{\oo}{_{\Omega}}

\newcommand{\bn}{\boldsymbol{n}}

\newcommand{\dn}{\partial_{\bn}}

\newcommand{\lhs}{left-hand side}
\newcommand{\rhs}{right-hand side}

\DeclareMathOperator{\deriv}{d}

\DeclareMathOperator{\dist}{dist}
\DeclareMathOperator{\dista}{d}
\DeclareMathOperator{\dom}{dom}

\DeclareMathOperator{\spa}{span}

\let\TeXchi\chi
\def\chi{{\setbox0 \hbox{\mathsurround0pt
$\TeXchi$}\hbox{\raise\dp0 \copy0 }}}

\newcommand{\nnt}{_{n,t}}

\newcommand{\calX}{{\mathcal X}}

\newcommand{\calA}{{\mathcal A}}

\newcommand{\calF}{{\mathcal F}}
\newcommand{\calE}{{\mathcal E}}

\newcommand{\calR}{{\mathcal R}}
\newcommand{\calB}{{\mathcal B}}

\newcommand{\calY}{{\mathcal Y}}

\newcommand{\dit}{\deriv\!t}

\newcommand{\dix}{\deriv\!x}

\newcommand{\dir}{\deriv\!r}

\newcommand{\ddt}{\frac{\deriv\!{}}{\dit}}

\newenvironment{giuliorev}{\color{red}}{\color{black}}
\newcommand{\III}{\begin{giuliorev}}
\newcommand{\EEE}{\end{giuliorev}}

\newenvironment{pinkrev}{\color{magenta}}{\color{black}}
\newcommand{\PII}{\begin{pinkrev}}
\newcommand{\PEE}{\end{pinkrev}}

\numberwithin{equation}{section}
\begin{document}

\title{A doubly fractional Cahn--Hilliard equation
\\ with singular potential:\\ regularity and the global attractor}

\author{Ahmed Bonfoh\\
Independent Researcher\\
02 BP: 20602, Lom\'e Cit\'e, Togo\\
E-mail: {\tt sanbonf@yahoo.fr}
\and
Maurizio Grasselli\\
Dipartimento di Matematica, Politecnico di Milano\\
Via Bonardi 9, 20133 Milano, Italy\\
E-mail: {\tt maurizio.grasselli@polimi.it}
\and
Giulio Schimperna\\
Dipartimento di Matematica, Universit\`a di Pavia,\\
and Istituto di Matematica Applicata\\
e Tecnologie Informatiche ``Enrico Magenes'' (IMATI),\\
Via Ferrata~5, I-27100 Pavia, Italy\\
E-mail: {\tt giulio.schimperna@unipv.it}
}

%\date{}

\maketitle
\begin{abstract}\noindent
 We consider a Cahn--Hilliard equation with constant mobility where the usual Laplace operators are replaced by spectral
 Laplace operators $(-\Delta)^\alpha$ and $(-\Delta)^\beta$ with homogeneous Neumann boundary conditions, for given $\alpha,\beta\in(0,1)$.
 The potential density is a generalization of the Flory--Huggins (or logarithmic) potential. We prove well-posedness and instantaneous regularization
 in two cases $\alpha + \beta \geq 1$ and $\alpha+\beta \leq 1$. Then, we define a dissipative dynamical system and we establish the existence of the global attractor, provided that $\alpha + \beta>\frac{1}{2}$ whenever $\alpha+\beta \leq 1$.
\end{abstract}

\vspace{2mm}

\noindent {\bf AMS (MOS) subject clas\-si\-fi\-ca\-tion:} 35R11, 35Q99, 37L30.

\bigskip
\bigskip
\smallskip

%%%%%%%%%%%%%%%%%%%%%%%%%%%%%%%%%%%%%%%%%%%%%%%%%%%%%%%%%%%%%%%%%%%%%%%%%%%%%%%%%%
%%%%%%%%%%%%%%%%%%%%%%%%%%%%%%%%%%%%%%%%%%%%%%%%%%%%%%%%%%%%%%%%%%%%%%%%%%%%%%%%%%

\section{Introduction}
\label{sec:intro}

The so-called Cahn--Hilliard equation was proposed in \cite{CH58} (see also \cite{C61,CH71})
to model the early stages of phase
separation in binary alloys. Since then it has been analyzed, numerically and
theoretically, in countless contributions (see, e.g., \cite{M19} and
references therein). One of the main
reason of this growing interest is due to the fact that phase separation is a common
feature of many different phenomena (see, for instance, \cite{FD22} and its references, see also \cite{D18,D24}). Among them, we recall
that the Cahn--Hilliard equation is used to describe the formation of biomolecular condensates (see, for instance, \cite{GL26}
and references therein). Also, it is the cornerstone of some mathematical models of tumor growth (see, e.g., \cite{CP25}).

Given a smooth bounded domain $\Omega\subset \RR^d$, $d\in\{2,3\}$, and a prescribed
final time $T>0$, we recall that the Cahn--Hilliard equation
can be written as a system, namely,
\begin{align*}
  & u_t -\Delta w = 0\\
  & w = -\Delta u + F^\prime (u)
\end{align*}
in $\Omega\times (0,T)$. Here $u$ denotes the relative concentration difference of the
two components of the binary system, $w$ is the chemical potential, that is, the
functional derivative of the free energy functional
$$
  \mathcal{E}(u)
   = \int_\Omega \left(  \frac12 \vert \nabla u\vert^2 + F(u)\right) \,\dix
$$
where the typical choice for $F$ is the Flory-Huggins potential, which is defined by
\begin{equation}\label{Flog}
   F(r) = (1+r)\ln(1+r)+(1-r)\ln(1-r)-\frac\lambda2 r^2, \quad r\in[-1,1],
   \quad \lambda \ge 0.
\end{equation}
This potential describes a competition between the mixing favored by Boltzmann--Gibbs entropy density
and the demixing modeled as a quadratic function, provided that $\lambda>2$. All the other constants have been set equal to the unity.
In particular, we have assumed that the mobility is constant. When the mobility depends on $u$, then the
theoretical analysis is still characterized by several open issues (see, e.g., \cite{CGGG25} and references therein).

The Cahn--Hilliard equation is obtained through a phenomenological argument. A more refined approach based on
microscopical considerations which accounts for long-range interactions and nonlocal diffusion (see \cite{BV16})
leads to formulate nonlocal versions of the Cahn--Hilliard equation
(see, for instance, to \cite{Gal18} and its references for a thorough discussion and motivations).
In these versions, one or both the Laplacians appearing in the original equation
are replaced with some kind of fractional Laplacian or with spatial nonlocal convolution operators with a smooth kernel.

Different nonlocal versions of the Cahn--Hilliard equation have been analyzed so far, qualitatively and numerically
(see, for instance, \cite{AM1,AM2,ASS1,ASS2,BMWH20,BS15,CGS1,DGL24,DF25,Gal17,GalP25,HLLS25,JL26,P25,WZF17,ZWWW20} and references therein).
In this contribution, in place of the Laplacians, we take their spectral fractional powers $(-\Delta)^\alpha$ and $(-\Delta)^\beta$
with homogeneous Neumann boundary conditions, for given $\alpha,\beta\in(0,1)$. We recall that the latter
are the typical boundary conditions for the Cahn--Hilliard equation. However, the present results can also be rephrased when
boundary conditions are periodic (i.e., when $\Omega$ is a torus) or when we are dealing with homogeneous Dirichlet boundary conditions.
%We actually point out from the very beginning that the (homogeneous) Dirichlet case could
%be considered as well (and is in fact mathematically simpler as the Dirichlet Laplacian
%is a {\sl strictly}\/ positive operator on $L^2(\Omega)$); our Neumann choice is motivated
%by the fact that this seems to be the standard setting in the framework of phase separation
%models.
More, precisely, we consider the following system:
\begin{align}\label{CH1-in}
  & u_t + (-\Delta)^\alpha w = 0,\\
 \label{CH2-in}
  & w = (-\Delta)^\beta u + f(u),
\end{align}
in $\Omega \times (0,T)$.
Thus, we are dealing with a ``doubly fractional'' version of the original Cahn--Hilliard equation with constant mobility.

%which corresponds to a ``doubly fractional'' version of the Cahn--Hilliard model for phase separation.
%In particular, $u$ denotes the order parameter (or phase-field) and $w$ is an auxiliary variable
%representing the chemical potential of the process.

%\bigskip

%\III ADD HERE SOME GENERAL MOTIVATION AND A PRESENTATION OF THE ASSUMPTIONS
%ON THE SINGULAR TERM \EEE

%\bigskip

A general class of fractional evolution problems, including system
\eqref{CH1-in}-\eqref{CH2-in} as a special case,
has been considered in \cite{CGS1} (see also \cite{CGS2,CGS3,CGS4}).
This is the starting point for the analysis
performed here. Roughly speaking, the authors of \cite{CGS1} proved
existence and uniqueness of a solution to the initial-boundary
value problem for \eqref{CH1-in}-\eqref{CH2-in} in the sense of
variational inequalities, as well as some regularity results
holding under additional conditions on the initial datum.
The setting of \cite{CGS1} is more
general compared to ours, as different classes of elliptic
operators, or boundary conditions, are addressed; moreover,
the authors also consider the viscous case obtained by inserting
an additional term $\delta u_t$, for given $\delta>0$, on the \rhs\
of \eqref{CH2-in}.

The main reason why in \cite{CGS1} solutions are constructed by means of
the theory of variational inequalities is, not surprisingly, related to the
difficulty of managing the singular term $f(u)$ in the fractional setting.
The main point is the following:
if $A$ denotes the Laplace operator $-\Delta$ complemented
with homogeneous Neumann or Dirichlet boundary conditions or in a periodic setting, then
its fractional power $A^s$, defined by means of
spectral theory
is, for any $s\in (0,1)$, a maximal monotone operator
in $L^2(\Omega)$. However, if $f_0\subset \RR\times \RR$
is a maximal monotone operator of ``singular''
type (i.e., whose {\sl domain}\/ is a bounded interval,
see Section~\ref{sec:main} below for more details),
then the so-called {\sl $L^2$-angle-condition}\/
is lacking, namely, if $(\cdot,\cdot)$ denotes the
scalar product in $L^2(\Omega)$, then it is not necessarily
true that
\begin{equation}\label{angle}
  (A^s u,f_0(u))\ge 0,
\end{equation}
since integration by
parts formulas, contrary to the nonfractional
case (cf.~\eqref{angle2} below), can not be used.
As a consequence, the sum $A^s + f_0(\cdot)$ is {\sl not}\/
maximal monotone in $L^2(\Omega)$, whence the choice in
\cite{CGS1} of using variational inequalities:
actually, that approach is equivalent to
using maximal monotonicity of the sum $A^s + f_0(\cdot)$
in the duality between $V_s=D(A^{s/2})$ (which is a
closed subspace of $H^s(\Omega)$) and its dual space.
Then, the composition operator $u\mapsto f_0(u)$
also needs to be intended in a relaxed sense as
$f_0(u)$ then lies in a negative order Sobolev space.

Here, we complement the results of \cite{CGS1} by
showing a number of additional regularity estimates
based on the very simple observation that, for
the spectrally defined Neumann fractional Laplacian
$A$, the ``concatenation property'' $A^r\circ A^s = A^{r+s}$
is satisfied for every $r,s>0$. As a consequence, it
is possible to use specific test
functions designed in such a way to reconstruct
the nonfractional Laplace operator $A$ by composition.
A simple example is given by taking $A^{1-\beta}f_0(u)$ in \eqref{CH2-in}, so that,
as the powers of $A$ are self-adjoint, one can use
monotonicity of $f_0$ to obtain
\begin{equation}\label{angle2}
  (A^\beta u, A^{1-\beta} f_0(u))
  = (A u , f_0(u))
  = \io f_0'(u) | \nabla u |^2
  \ge 0,
\end{equation}
where no boundary term occurs in view of the choice
of no-flux conditions.
As usual, in view of the singular character of $f_0$,
the above is a formal property, but it can be easily
justified by regularization.

Remarkably, at least in the Dirichlet case,
for other types of fractional Laplace operators
(like, for instance, the ``regional'' fractional
Laplacian, or the ``restricted'' fractional Laplacian)
defined by means of a convolution kernel, as also observed
in \cite{ASS1}, the angle condition \eqref{angle} holds
also for $s\in(0,1)$, whereas the concatenation property
$A^r\circ A^s = A^{r+s}$ generally fails: as a consequence
the regularity theory for the fractional system
\eqref{CH1}-\eqref{CH2} in this alternative setting
is completely different with respect to the
case of spectral operators.

The above observation permits us to identify two different
regimes corresponding, respectively, to the ``strongly
regularizing'' case $\alpha+\beta\ge 1$ and to the
``weakly regularizing'' case $\alpha+\beta\le 1$
(the two regimes overlap in the special case
$\alpha+\beta = 1$). Actually, expressing
\eqref{CH1-in}-\eqref{CH2-in} as a single equation, namely
\begin{equation}\label{CH12-in}
  u_t + (-\Delta)^{\alpha+\beta} u
   + (-\Delta)^{\alpha} f(u) = 0,
\end{equation}
one can see that in the strongly regularizing regime
the combined smoothing effect of the two Laplace operators is
at least as strong as in the (semilinear) heat equation,
whereas the weakly regularizing regime is more difficult
to address precisely because of the poor smoothing effect
of the operator $(-\Delta)^{\alpha+\beta}$ for
$\alpha+\beta\le 1$. We will see that the assumptions on
the initial datum, as well as the a priori estimates, partially
differ in the two regimes.

We establish well-posedness and instantaneous regularization in both regimes.
Also, using the theory of infinite-dimensional dissipative dynamical systems (see \cite{Te}),
we prove the existence of the global attractor in a convenient phase-space.
However, in the ``weakly regularizing" case, we need to require $\alpha+\beta > \frac{1}{2}$
in order to have asymptotic compactness of the corresponding semigroup
(see Section \ref{sec:main} for details).

Possible future developments of the present work are still concerned with the longtime behavior
of solutions. More precisely, the existence of an exponential attractor and the convergence
of a solution to a single equilibrium. In both cases a crucial role is played by the so-called
strict separation property, that is, the fact that $u$ stays uniformly away from the pure phases
from a certain time on (see \cite{GalP25} and references therein). In the case of fractional
Cahn--Hilliard equations, this property has been proven so far only in the case $\alpha=1$,
in dimension two (see \cite{GGG23,GalP25}). It is also worth observing
that to establish convergence to a single equilibrium we would also need a {\L}ojasiewicz--Simon
inequality (see, for instance, \cite{ASS2} for a non-spectral fractional case).
Another interesting and non-trivial issue, would be the analysis of a doubly
fractional Cahn--Hilliard equation with an inertial term $\delta u_{tt}$
in \eqref{CH2-in}, for some $\delta>0$, possibly taken small enough
(see, e.g., \cite{GSSZ, GSZ1, GSZ2} and references therein).

The plan of this paper goes as follows. In Section \ref{sec:main} we introduce our main assumptions
and fix some notation. Then, we state our main results for the  ``strongly
regularizing'' case and for the ``weakly regularizing'' case. Section \ref{sec:apriori} is devoted
to a number of a priori estimates which will be used in Section \ref{sec:proof} to prove the main
results.

%%%%%%%%%%%%%%%%%%%%%%%%%%%%%%%%%%%%%%%%%%%%%%%%%%%%%%%%%%%%%%%%%%%%%%%%%%%%%%%%%%
%%%%%%%%%%%%%%%%%%%%%%%%%%%%%%%%%%%%%%%%%%%%%%%%%%%%%%%%%%%%%%%%%%%%%%%%%%%%%%%%%%

\section{Assumptions and main results}
\label{sec:main}

{\bf Assumptions on the semilinear term.}~~%
We let $f_0\subset \RR\times \RR$ be a maximal monotone operator
(we refer to the monographs \cite{Ba,Br} for the underlying
convex analysis background). In order to avoid unnecessary
technical complications, we also assume $f_0$ to be
single-valued and normalized so that
\begin{equation}\label{dombeta}
  \overline{\dom f_0}=[-1,1], \qquad 0\in f_0(0),
\end{equation}
where we recall that the {\sl domain}\/ $\dom f_0\subset\RR$ is the set
of those $r\in\RR$ such that $f_0(r)$ is not empty. The above choice
is consistent with the ansatz that the normalized values $r=\pm1$ correspond
to the pure states or configurations of a phase transition process.
Then, we observe (again, see \cite{Ba} or \cite{Br})
that there exists a (unique) convex and lower semicontinuous
function $F_0:\RR\to[0,+\infty]$ with $\overline{\dom F_0}=[-1,1]$
and  $0=F_0(0)$, such that $f_0=\de F_0$,
$\de$ denoting here the subdifferential of convex analysis.
We recall that, by definition, the domain $\dom F_0$ is the set where $F_0$
takes finite values. As $f_0$ is single-valued, it actually
turns out that $F_0$ is $C^1$ at least in the interior of its
domain, so that $f_0$ can be thought to coincide with
the derivative of $F_0$ at least in $(-1,1)$.
Then, the potential $F$ is obtained by adding to $F_0$
a nonconvex part:
\begin{equation}\label{defi:fF}
  F(r) := F_0(r) - \frac\lambda2 r^2, \qquad
   f(r) = f_0(r) - \lambda r,
\end{equation}
where $\lambda\ge 0$ is a given constant.
\beos\label{flory}
 We may notice that, in the specific case of the Flory-Huggins potential \eqref{Flog},
 it turns out that $\dom F_0=[-1,1]$
 as $f_0(r)=\log(1+r)-\log(1-r)$ is summable for $|r|\sim 1$.
\eddos
\noindent%
We will see in the sequel how one
can use $F_0$ in order to define a proper phase space where
\eqref{CH1-in}-\eqref{CH2-in} can be interpreted as a dissipative
dynamical system. In a sense, that will rely on a ``fractional variant''
of the approach devised in \cite{RS}.

In order to state a proper variational formulation of the system, we
also need to introduce some preparatory material regarding the
fractional operators $A^s$. We mostly follow the approach of
\cite[Section~2]{CGS1} to which we refer the reader for additional
details.

That said, we let $H := L^2(\Omega)$ and $V := H^1(\Omega)$.
We will generally write $H$ in place of $H^d$
(with similar notation for other spaces), whenever vector-valued
functions are considered. We denote by $(\cdot,\cdot)$ the
standard scalar product of~$H$ and by
$\| \cdot \|$ the associated Hilbert norm. Next, we
denote by $A$ the Neumann Laplacian seen as an unbounded linear
operator on $H:=L^2(\Omega)$ with domain
\begin{equation}\label{defi:W}
  H^2_{\bn}(\Omega) := \big\{ v\in H^2(\Omega):\ \dn v = 0
  \ \text{ a.e. on }\,\de\Omega\big\},
\end{equation}
$\bn$ standing, here and below, for the outer normal unit vector to $\de\Omega$.
As $A$ is a nonnegative operator, for $s>0$ we can denote by
$A^s$, its (spectrally defined) $s$-power. Again, we refer
to \cite[Section~2]{CGS1} for details; however, we employ here
a slightly different notation; namely, we set
\begin{equation}\label{defi:DAs}
  V_s:=D(A^{s/2}), \quext{for }\,s\ge 0,
\end{equation}
whereas the authors of \cite{CGS1} used $V_s=D(A^s)$. Actually,
we decided for the choice \eqref{defi:DAs} as in this way,
roughly speaking, the index $s$ in $V_s$ corresponds to
the expected Sobolev regularity: for instance, for $s=1$,
it holds that $V_1=D(A^{\frac{1}{2}})=H^1(\Omega)=V$.

In view of its spectral definition
(see \cite[(2.7)]{CGS1}), $A^s$ is also a self-adjoint operator,
and there holds the natural concatenation property
\begin{equation}\label{conca}
   A^{r} (A^s u) = A^{r+s} u
    \quext{for every }\,u\in V_{2r+2s}.
\end{equation}
Next, in order to introduce a convenient (Hilbert) norm in $V_s$,
for any $v\in H$, we indicate by $v\oo$ the spatial mean
of $v$, namely
\begin{equation}\label{defi:voo}
  v\oo:= \frac1{|\Omega|} \io v,
\end{equation}
$|\Omega|$ standing for the $d-$Lebesgue measure of $\Omega$.
We can then endow the space $V_s$, $s>0$, with
\begin{equation}\label{norm:s}
  \| v \|_s^2 := v\oo^2 + \| A^{s/2} v \|^2
   = v\oo^2 + \| A^{s/2} (v-v\oo) \|^2,
   \quext{for }\,v\in V_s,
\end{equation}
the second inequality following from the fact that $A^{s/2} 1 = 0$
since the first eigenvalue of the Neumann Laplacian is $0$
and the constant function $1$ is an associated eigenvector.
We decided to use the norm \eqref{norm:s} as the mean value
of the solution $u$ is a conserved quantity in the evolution.
This quantity naturally occurs in several estimates.
We also remind that, $V_s$ is a closed subspace of $H^s(\Omega)$ and the norm
 \eqref{norm:s} is equivalent to the standard $H^s$-Sobolev norm.

In order to prevent misunderstandings, it is worth writing
explicitly a specific consequence of the above choice, namely
\begin{equation}\label{norm:s2}
   ( A^{s/2} v, A^{s/2} v ) = \| v - v\oo \|_s^2,
  \quext{for }\,v\in V_s,
\end{equation}
where the quantity $v\oo$ cannot be omitted from the \rhs,
unless, of course, it is $0$. Actually, setting $H_0:=\{v\in H:\ v\oo = 0\}$,
we see that the operator $A$, if restricted to $D(A)\cap H_0$, is injective.

Hence, as far as $\zeta \in H_0$, for $s>0$
one can define as $A^{-s} \zeta$ the (unique) weak solution $u$
of the elliptic problem
\begin{equation}\label{elli:s}
  u\in V_ {2s} \cap H_0, \qquad A^s u = \zeta.
\end{equation}
Next, for $s>0$ we introduce the dual space
\begin{equation}\label{dual:s}
  V_{-s}:= (V_s)^*.
\end{equation}
Then, identifying $H$ with its topological dual by means of the
usual scalar product, for every $s>0$ we have the chain of dense
and continuous embeddings $V_s\subset H\subset V_{-s}$.

To interpolate between the spaces $V_s$, we shall use
several times the following well-known interpolation inequality:
\begin{equation}\label{Vtheta}
  \| v \|_{\theta s_1 + (1-\theta) s_0} \le c
   \| v \|_{s_1}^\theta \| v \|_{s_0}^{1-\theta},
   \quext{for every }\,s_0,s_1 \in \RR,~~\theta\in[0,1].
\end{equation}
We shall abuse a bit the notation since the above properly holds
in the Sobolev $H^s(\Omega)$-setting, while here we are using it in
the $V_s$-scale, which is not completely equivalent.
Nevertheless, as $\Omega$ is assumed to be smooth,
by elliptic regularity it turns out that, for every
$s>0$, $V_s$ is a closed subspace of $H^s(\Omega)$;
correspondingly, the norm \eqref{norm:s2} is equivalent to
the canonical Sobolev norm of $H^s(\Omega)$.
The duality between $V_{-s}$ and $V_s$ will be sometimes indicated
by $\duav{\cdot,\cdot}_s$. Notice in particular that
\begin{equation}\label{triplet}
  \duav{v,z}_s = (v,z)
   \quext{for every }\,v,z\in V_s.
\end{equation}
It is also clear from the spectral definition of the powers of $A$
that, for every $s\in (0,1)$, $r\ge 2s$, $A^r$ acts as a linear
and continuous operator from $V_r$ to $V_{r-2s}$ as these spaces
are endowed with the norms \eqref{norm:s}.
More generally, for every $r\in \RR$, $A^s$ can be extended in
a natural way to a linear and continuous operator
(still denoted by the same letter) acting from $V_r$ to $V_{r-2s}$.
For $r\in [0,2s)$, one can for instance set
\begin{equation}\label{triplet2}
  \duav{A^s v,z}_{2s-r} := (A^{r/2} v, A^{s-r/2} z)
   \quext{for every }\,v\in V_r,~~z\in V_{2s-r},
\end{equation}
whereas for $r<0$ one defines
\begin{equation}\label{triplet3}
  \duav{A^s v,z}_{2s-r} := \duav{v,A^{s} z}_{-r}
   \quext{for every }\,v\in V_r,~~z\in V_{2s-r}.
\end{equation}
Clearly, the above properties can be also
combined in various ways with the concatenation
property \eqref{conca}.
We refer the reader to \cite[Sec.~3]{CGS1} for a more extensive
survey of the Neumann spectral fractional Laplacian, including
detailed proofs of several useful properties.

We can now state our main theorems. The first
set of results refers to the ``strongly regularizing''
situation in which $\alpha + \beta \ge 1$. In this
case, as already observed (cf.\ \eqref{CH12-in}),
%
%system \eqref{CH1}-\eqref{CH2} can be equivalently
%rewritten as the single equation
%
%\begin{equation}\label{CH}
%   u_t + A^{\alpha + \beta} u + A^\alpha f(u) = 0,
%\end{equation}
%
%we see that
%
the combined smoothing effects of the two operators is
at least as big as that of the Laplace operator, and,
for this reason, the analysis of the system turns out
to be a bit simpler. Well posedness in the class of
weak solution is given by the following:
\bete\label{teo:exi1}
 Let the\/ {\rm ``Assumptions on the semilinear term''} detailed above hold
 and let $\alpha,\beta\in(0,1)$ with $\alpha+\beta \ge 1$. If the
 initial datum is such that
 \begin{equation}\label{init:beta}
    u_0 \in V_\beta, \qquad
     F_0(u_0) \in L^1(\Omega),
 \end{equation}
 %
 %where $F_0$ denotes the convex part of the potential.
 %
 then there exists a unique pair $(u,w)$, called ``weak solution'', such that
 \begin{align}\label{u:11}
   & u \in H^1(0,T;V_{-\alpha}) \cap L^\infty(0,T;V_\beta) \cap L^2(0,T;V_{1+\beta}),\\
  \label{w:11}
   & w \in L^2(0,T;V_\alpha),\\
  \label{F:11}
   & F_0(u) \in L^\infty(0,T;L^1(\Omega)),\\
  \label{f:11}
   & f_0(u) \in L^2(0,T;V_{1-\beta}),
 \end{align}
 solving, for almost any $t\in (0,T)$, the system
 \begin{align}\label{CH1}
   & u_t + A^\alpha w = 0 \quext{in }\,V_{-\alpha},\\
  \label{CH2}
   & w = A^\beta u + f(u)  \quext{in }\,V_{1-\beta},
 \end{align}
 and satisfying the mass conservation property
 \begin{equation}\label{mass:1}
   \frac{1}{|\Omega|} \io u(\cdot,t)
    = \frac{1}{|\Omega|} \io u_0(\cdot) =: m
   \quext{for every }\,t\in[0,T],
 \end{equation}
 and the initial condition
 \begin{equation}\label{u0}
    u|_{t=0} = u_0
     \quext{a.e.\ in }\,\Omega.
 \end{equation}
 Moreover, defining the (fractional) energy functional
 \begin{equation}\label{def:E}
   \calE(u) = \frac12 \| u-m \|_\beta^2 + \io F(u) \,\dix,
 \end{equation}
 there holds the energy equality
 \begin{equation}\label{en:eq}
   \calE(u(t)) = \calE(u(s))
    - \int_s^t \| w(r) - w\OO(r) \|_{\alpha}^2 \,\dir,
 \end{equation}
  for every $0\le s<t \le T$.
\ente
\noindent
\beos\label{rem:cont}
 As a byproduct of the energy equality \eqref{en:eq}, it is not difficult
 to check that, in fact, the second of \eqref{u:11} may be
 improved to get $u\in C^0([0,T];V_\beta)$.
 More precisely,
 solution trajectories are continuous in time with respect to the
 metric of the phase space $\calX_\beta$ defined below.
\eddos
\noindent%
Observe that uniqueness and the energy identity allow
us to extend the solution to $[0,+\infty)$. Thus, we can now state
the smoothing properties of the globally defined weak solution.
This is a basic step towards the analysis of its longtime behavior.
\bete\label{teo:rego1}
 Let the assumptions of\/ {\rm Theorem~\ref{teo:exi1}}
 hold. Then, for every $\tau>0$,
 any globally defined weak solution $u$ satisfies the following additional
 regularity properties:
 \begin{align}\label{u:12}
   & u \in W^{1,\infty}(\tau,+\infty;V_{-\alpha}) \cap H^1(\tau,\tau+1;V_\beta)
     \cap L^\infty(\tau,+\infty;V_{1+\beta}),\\
  \label{w:12}
   & w \in L^\infty(\tau,+\infty;V_\alpha),\\
  \label{f:12}
   & f_0(u) \in L^\infty(\tau,+\infty;V_{1-\beta}).
 \end{align}
\ente
\noindent%
\beos\label{rem:begin}
 As happens for the nonfractional Cahn-Hilliard equation, it is not difficult
 to realize that conditions \eqref{u:12}-\eqref{f:12} hold also for $\tau = 0$
 under (natural) additional assumptions on the initial datum.
\eddos
\noindent%
Our next result is devoted to investigating the long-time
behavior of solutions within the theory of infinite-dimensional dynamical systems.
To this aim, we need to recall a number of preliminary definitions and tools.
For what concerns the general theory, we follow the nowadays standard
terminology of \cite{Ha,Te}, whereas for our specific metric setting,
as already observed, we adapt the approach of \cite{RS}.
First of all, we recall that, if a metric space $(X,\dista_X)$ is the phase space of
a dynamical process $\Sigma(\cdot)$, a set $K \subset X$ is said to be uniformly
attracting whenever, for any bounded set $B \subset X$, there holds that
\begin{equation}\label{def:attracting}
  \lim_{t\nearrow +\infty} \dist(\Sigma(t)B, K) = 0,
\end{equation}
where $\dist$ denotes the {\sl unilateral Hausdorff distance}\/
of the set $\Sigma(t)B$ from $K$, with respect to the metric of $X$,
namely,
\begin{equation}\label{def:Hau}
  \dist(\Sigma(t)B, K) := \sup_{z\in \Sigma(t)B}
   \inf_{k\in K} \dista_X(z, k).
\end{equation}
Moreover, a set $\calA$ is the global (or ``universal'')
attractor of the  semigroup $\Sigma(\cdot)$ iff $\calA$ is uniformly
attracting and compact in $X$ and is fully invariant with
respect to $\Sigma(\cdot)$, i.e., $\Sigma(t)\calA = \calA$ for all $t\ge 0$.

Then, as here $\Sigma(\cdot)$ will indicate the evolutionary process
associated to weak solutions, in order to settle it in a proper
phase space we set, for every $s>0$,
\begin{equation}\label{def:Xs}
   \calX_s := \big\{ v \in V_s:\ F_0(v) \in L^1(\Omega) \big\}.
\end{equation}
Then, following \cite{RS}, it is easy to check that $\calX_s$
is a complete metric space with respect to the distance
\begin{equation}\label{metr:Xs}
  \dist_s(v,w)  := \| v - w \|_s + \| F_0(v) - F_0(w) \|_{L^1(\Omega)},
\end{equation}
Taking into account the regularity conditions \eqref{u:11} and \eqref{F:11},
it then turns out to be natural to use the phase space
\begin{equation}\label{def:Xbetam}
   \calX_\beta^m := \big\{ v \in \calX_\beta:\ v\oo = m \big\},
\end{equation}
where $m\in (-1,1)$ is the assigned (and conserved) mean value of
the initial datum.
\beos\label{dist:simple}
 In the case when $D(F_0)$ is the {\sl closed}\/ interval $[-1,1]$
 (as happens, for instance, in the case of the logarithmic potential
 \eqref{Flog}), then the second summand in \eqref{metr:Xs} plays no role
 since $F_0$ is bounded and continuous in $[-1,1]$ so that the convergence
 $v_n\to v$ in $V_\beta$ automatically implies that $F_0(v_n)\to F_0(v)$
 in $L^1(\Omega)$ thanks to the dominated convergence theorem. Hence,
 in that case one may think $\calX_\beta^m$ to coincide with the (closed)
 subset of $V_\beta$ consisting of the functions $v$ such that
 $-1 \le v(\cdot)\le 1$ almost everywhere in $\Omega$ and $v\oo=m$ (cf. \cite[Rem.~4.2]{MZ}).
\eddos
In Theorem\ \ref{teo:large1} below, we will address
the dissipativity of $\Sigma(\cdot)$ in $\calX_\beta^m$ and
quantify the parabolic smoothing properties
which entail the asymptotic compactness of $\Sigma(\cdot)$, that is,
the basic ingredient to establish the existence of the global
attractor. We begin by introducing a further functional structure.
Namely, for $s>0$, $\sigma\ge 0$, we set
\begin{equation}\label{def:Ys}
  \calY_{s,\sigma} := \big\{ u \in \calX_s :\ f_0(u) \in V_{\sigma} \big\},
   \qquad \calY_{s,\sigma}^m := \calY_{s,\sigma} \cap \calX_s^m.
\end{equation}
This is a metric space with respect to the ``graph distance''
\begin{equation}\label{metr:Ys}
  \dist_{s,\sigma}(v,w)  := \| v - w \|_s + \| f_0(v) - f_0(w) \|_{\sigma}.
\end{equation}
More precisely, along the lines of \cite[Prop.\ 3.15]{RS}, one
can easily prove that
\bepr\label{pro:RS}
 Let $s_1<s_2$ and $\sigma \ge 0$. Then, it turns out that
 $\calY_{s_2,\sigma} \hookrightarrow \calX_{s_1}$ with compact embedding;
 namely, if $\{u_n\}$ is a bounded sequence in $\calY_{s_2,\sigma}$
(with respect to the metric\/ \eqref{metr:Ys}), then there exist $u\in \calX_{s_1}$
 and a non-relabelled subsequence of $n\nearrow \infty$ such that
 $\dist_{s_1}(u_n,u)\to 0$.
\empr
\noindent%
With the above machinery at hand, we can now state
our result regarding dissipativity and asymptotic
compactness of the dissipative dynamical
system $(\calX_\beta^m,\Sigma(t))$ in the ``strongly regularizing''
regime:
\bete\label{teo:large1}
 Let the assumptions of\/ {\rm Theorem~\ref{teo:exi1}} hold. Then, the weak solutions
 provided by\/ {\rm Theorem~\ref{teo:exi1}} generate a closed dissipative semigroup $\{\Sigma(t)\}_{t \geq 0}$
 acting on $\calX_\beta^m$; namely, there exists an absorbing set, that is, a
 metric-bounded set $\calB_0\subset \calX_\beta^m$,
 such that, for every metric-bounded set
 $B\subset \calX_\beta^m$, there exists $T_0>0$
 depending only on the choice of $B$, such that
 \begin{equation}\label{abso}
   \Sigma(t) B \subset \calB_0 \quext{for every }\,t\ge T_0.
 \end{equation}
 In addition, $\Sigma(\cdot)$ satisfies the following
 smoothing property: there exists a set $\calB_1$, with
 \begin{equation}\label{smooth:1}
    \calB_1\ \ \text{bounded in }\,\calY_{1+\beta,1-\beta}^m
 \end{equation}
 such that $\Sigma(1)\calB_0 \subset \calB_1$. Hence, $(\calX_\beta^m,\Sigma(t))$
 has the global attractor which is metric-bounded in $\calY_{1+\beta,1-\beta}^m$.
\ente

\medskip

\noindent%
We now move to our second set of results, referring to
the ``weakly regularizing'' case $\alpha+\beta\le 1$.
We observe that, particularly when the strict inequality holds,
equation \eqref{CH12-in} enjoys weaker smoothing properties compared to
the semilinear heat equation. For this reason, the situation
looks a bit more delicate, especially with respect to regularization properties of
the solution.

As before, we start with stating the well-posedness in the class of weak solutions:
\bete\label{teo:exi2}
 Let the\/ {\rm ``Assumptions on the semilinear term''}
 hold and let $\alpha+\beta \le 1$. If the initial datum is such that
 \begin{equation}\label{init:beta2}
    u_0 \in V_{1-\alpha}, \qquad
     F_0(u_0) \in L^1(\Omega),
 \end{equation}
 then, there exists a unique pair $(u,w)$, called ``weak solution'', such that
 \begin{align}\label{u:21}
   & u \in H^1(0,T;V_{-\alpha}) \cap L^\infty(0,T;V_{1-\alpha})
     \cap L^2(0,T;V_{1+\beta}),\\
  \label{w:21}
   & w \in L^2(0,T;V_\alpha),\\
  \label{F:21}
   & F_0(u) \in L^\infty(0,T;L^1(\Omega)),\\
  \label{f:21}
   & f_0(u) \in L^2(0,T;V_{\alpha}),
 \end{align}
 solving, for almost any $t\in (0,T)$, the system
 \begin{align}\label{CH12}
   & u_t + A^\alpha w = 0 \quext{in }\,V_{-\alpha},\\
  \label{CH22}
   & w = A^\beta u + f(u)  \quext{in }\,V_{\alpha},
 \end{align}
 and satisfying the mass conservation property\/ \eqref{mass:1}
 as well as the initial condition\/ \eqref{u0}. Also,
 the energy equality \eqref{en:eq} holds
 for every $0\le s<t\le T$.
\ente
\noindent
\beos\label{rem:cont2}
 As in Theorem~\ref{teo:exi1}, the energy equality \eqref{en:eq}
 implies that $u\in C^0([0,T];V_\beta)$ (cf.~Remark~\ref{rem:cont}).
 This fact, combined with the second of \eqref{u:21}, also implies
 that $u\in C_w^0([0,T];V_{1-\alpha})$.
 On the other hand, it is not obvious
 whether (strong) continuity could also hold
 with respect to the $V_{1-\alpha}$-norm,
 at least starting from $t=0$. Indeed, the entropy relation,
 being an {\sl inequality}, cannot be use as a source
 of additional time regularity. On the other hand,
 thanks to asymptotic compactness of solutions,
 we will see in Theorem~\ref{teo:rego2} below
 that, in the case $\alpha+\beta>1/2$, continuity in time
 holds over $(0,T]$ with respect to a better norm
 (see Theorem~\ref{teo:rego2} and Remark~\ref{sigma:S} below).
\eddos
\beos\label{rem:entro}
 Comparing the regularity conditions \eqref{u:21}-\eqref{f:21} with their
 counterparts \eqref{u:11}-\eqref{f:11} holding for $\alpha+\beta\ge 1$,
 we see that they differ in the regularity of $f_0(u)$ and in the space
 $V_s$ in which $u$ stays uniformly bounded with respect to time.
 Actually, also in agreement with the requirements \eqref{init:beta},
 \eqref{init:beta2} on the initial datum, one has $s=\beta$
 for $\alpha+\beta\ge 1$ and $s=1-\alpha$  for $\alpha+\beta\le 1$
 (not surprisingly, for $\alpha+\beta=1$ the conditions overlap
 as, then, $\beta=1-\alpha$). As will be clear from the proof, this
 is related to the fact that, in the ``weakly regularizing''
 regime, the information provided by the ``entropy'' bound
 is somewhat stronger than the one resulting from the energy
 equality.
\eddos
\noindent
As before, thanks to uniqueness and the energy identity, we can
again extend uniquely our solution to the whole $[0,+\infty)$,
that is, we can deal with a globally defined solution. For what
concerns its asymptotic regularization properties,
Theorem~\ref{teo:rego1} can be modified as follows:
\bete\label{teo:rego2}
 Let the assumptions of\/ {\rm Theorem~\ref{teo:exi2}} hold.
 Then, for every $\tau >0$, any globally defined weak solution satisfies
 the following additional regularity properties:
 \begin{align}\label{u:22}
   & u \in W^{1,\infty}(\tau,+\infty;V_{-\alpha})
    \cap H^1(\tau,\tau+1;V_\beta) \cap C^0([\tau,+\infty);V_\sigma),
     \quext{for every }\,\sigma\in[0,\alpha+2\beta), \\
  \label{w:22}
   & w \in L^\infty(\tau,+\infty;V_\alpha),\\
  \label{f:22}
   & f_0(u) \in L^\infty(\tau,+\infty;V_{S}),
   \quext{for every }\, S \in [0,\alpha).
 \end{align}
\ente
\beos\label{sigma:S}
 Concerning the last of conditions \eqref{u:22} and condition \eqref{f:22},
 we observe that the natural regularity scale would suggest
 the validity of \eqref{u:22} with $\sigma=\alpha+2\beta$ and of
 \eqref{f:22} with $S = \alpha$. However, at the moment we are not able to
 get these ``optimal'' conditions. The reason stands in the fact that
 our proof is based on a rather delicate interpolation argument,
 for which the case $\sigma=\alpha+2\beta$ is the ``limiting'' one.
 As a consequence, the uniform boundedness of $u$ seems to
 fail with respect to the Sobolev norm of $V_{\alpha+2\beta}$
 (see the proof below for details).
\eddos
\beos\label{rem:entro2}
 The regularity properties \eqref{u:22}-\eqref{f:22} are derived by
 exploiting a proper version of the so-called ``second energy estimate'',
 which is a ``classical'' a priori bound for the Cahn--Hilliard system,
 fully compatible with the singular
 term $f(u)$. Complementing Remark~\ref{rem:entro}, we may
 notice an interesting fact: while the first two conditions in
 \eqref{u:22} always improve the regularity of $u_t$
 characterizing weak solutions (cf.\ the first of \eqref{u:21}),
 comparing the third condition in \eqref{u:22} with the
 second of \eqref{u:21}, we see that we get an actual improvement
 only in the case when $\alpha+2\beta > 1-\alpha$, i.e.,
 $\alpha + \beta >1/2$. If the opposite holds, the information
 contained in the entropy estimate, for what concerns the
 uniform-in-time regularity of $u$, is not only stronger
 than the outcome of the ``energy estimate'', but also of
 that of the ``second energy estimate''. This is due
 to the poor regularizing effect of the combined operators
 $A^\alpha$, $A^\beta$ when $\alpha+\beta\le 1/2$. In
 particular, as we will see in the statement of the next
 result, the asymptotic smoothing
 properties necessary to guarantee the existence of the
 global attractor seem to be lacking for $\alpha+\beta\le 1/2$.
\eddos
\noindent%
\bete\label{teo:large2}
 Let the assumptions of\/ {\rm Theorem~\ref{teo:exi2}} hold.
 Then the solutions provided by\/ {\rm Theorem~\ref{teo:exi2}}
 generate a closed dissipative semigroup $\{\Sigma(t)\}_{t \geq 0}$
 acting on $\calX_{1-\alpha}^m$;
 namely, there exists an absorbing set, that is a
 metric-bounded set $\calB_0\subset \calX_{1-\alpha}^m$ such that,
 for every metric-bounded set $B\subset \calX_{1-\alpha}^m$,
 there exists $T_0>0$, depending only on the choice of $B$, such that
 \begin{equation}\label{abso2}
   \Sigma(t) B \subset \calB_0 \quext{for every }\,t\ge T_0.
 \end{equation}
 In addition to that, if\/ $\frac{1}{2} < \alpha+\beta \le 1$, then
 $\Sigma(\cdot)$ satisfies the following smoothing property: there
 exists a set $\calB_1$, with
 \begin{equation}\label{smooth:2}
    \calB_1\ \ \text{bounded in }\,\calY_{\sigma,S}^m,
 \end{equation}
 where $\sigma$ and $S$ are as in\/ \eqref{u:22}, \eqref{f:22},
 respectively,
 such that $\Sigma(1)\calB_0 \subset \calB_1$.
 Hence, the dissipative dynamical system $(\calX_{1-\alpha}^m,\Sigma(t))$
 has the global attractor which is metric-bounded in $\calY_{\sigma,S}^m$.
\ente
\beos\label{on:reg2}
 Property \eqref{smooth:2} has to be understood as follows. For
 every $s,\sigma$ in the above detailed range, there exists
 $C(\sigma,S)>0$ such that every element $v\in \calB_1$ satisfies
 \begin{equation}\label{bound:abso}
    \| v \|_{\sigma} + \| f_0(v) \|_S \le C(\sigma,S).
 \end{equation}
 However, we cannot exclude that $C(\sigma,S)$
 could diverge if
 one lets $\sigma\nearrow \alpha+2\beta$ or $S\nearrow\alpha$.
 It is also worth noting that assumption $\alpha+\beta>1/2$ is essential
 in order to have proper asymptotic compactness. Indeed, as, then,
 $\alpha + 2\beta > 1 - \alpha$, we can take
 $\sigma$ in \eqref{u:22}, \eqref{smooth:2} so
 large that $\sigma > 1 - \alpha$, in such a way that the
 last of \eqref{u:22} provides an actual improvement of
 the second \eqref{u:21}.
\eddos
%

%%%%%%%%%%%%%%%%%%%%%%%%%%%%%%%%%%%%%%%%%%%%%%%%%%%%%%%%%%%%%%%%%%%%%%%%%%%%%%%%%%
%%%%%%%%%%%%%%%%%%%%%%%%%%%%%%%%%%%%%%%%%%%%%%%%%%%%%%%%%%%%%%%%%%%%%%%%%%%%%%%%%%

\section{A priori estimates}
\label{sec:apriori}

We detail here all the a priori estimates available for system \eqref{CH1}-\eqref{CH2},
which will help us identifying various classes of solutions under
different conditions on $\alpha$, $\beta$ and on the initial datum.
We will proceed in a formal way so to emphasize
the regularity consequences of our assumptions without insisting on technical points;
then, in the next section, we will see how these estimates could be made rigorous in
the framework of a proper approximation of the system and also how we can extract
from them the asymptotic properties of trajectories required for the long
time analysis.

%%%%%%%%%%%%%%%%%%%%%%%%%%%%%%%%%%%%%%%%%%%%%%%%%%%%%%%%%%%%%%%%%%%%%%%%%%%%%%%%%%

\subsection{Fundamental estimates}
\label{subsec:apr1}

In this subsection we obtain the minimal estimates that are required in order to prove existence
of at least one weak solution independently of the conditions assumed on the exponents
$\alpha$ and $\beta$.

\medskip
\noindent%
{\bf Conservation of mass.}\ \
Testing \eqref{CH1} by $1$ and using that $A^s 1=0$ for every $s>0$,
we immediately obtain
\begin{equation}\label{mass}
  \ddt u\oo = 0.
\end{equation}
We recall that, in the sequel, the conserved mass $u\oo$ will be denoted by $m$ (see \eqref{mass:1}).

\medskip
\noindent%
{\bf Energy estimate.}\ \
This is the basic variational property characterizing the structure of the system.
From the equations, it can be reconstructed simply by testing \eqref{CH1} with $w-w\oo$
and \eqref{CH2} with $u_t$, Then, recalling \eqref{def:E} and noting that $(u_t)\oo=0$ thanks to \eqref{mass},
we readily deduce the energy relation
\begin{equation}\label{energy}
  \ddt \calE(u) + \| w-w\oo \|_\alpha^2 = 0.
\end{equation}
Of course at this level the argument is formal. However, in the next
section, we shall prove that the above equality holds under the assumptions
of Theorem~\ref{teo:exi1}.
%{\color{red} In particular,
%we will comment in Section~\ref{sec:proof} below about the validity of the equal sign}.

As our main interest lies in the long-time behavior of solutions,
it is also convenient to modify \eqref{energy} a bit in order
to obtain a {\sl dissipative}\/ inequality. This is standardly
accomplished by testing \eqref{CH2} with $u-m$. We find
\begin{equation}\label{co:21}
   \| u-m \|_\beta^2
    + \io f(u) ( u - m )
    = \io w ( u - m)
    = \io ( w - w\OO) ( u - m).
\end{equation}
Then, by simple considerations (see, e.g.\ \cite{MZ} for details), the second term
on the \lhs\ can be controlled from below as follows:
\begin{equation}\label{co:22}
   \io f(u) ( u - m )
    \ge \kappa \io | f(u) |
     + \kappa \io F(u)
   - c.
\end{equation}
From now on the (small) constant $\kappa>0$ and the
(possibly large) constant $c>0$ depend, in an explicitly computable way,
only on the assigned parameters of the system, including the conserved
mean value $m$. They are otherwise independent of the choice of the initial
datum. As is customary, the values of $\kappa$ and $c$ will be allowed to vary
on occurrence.

On the other hand using the fractional version of the Poincar\'e-Wirtinger inequality
(see \cite[Prop.~3.1]{CGS1}), we deduce
\begin{equation}\label{co:23}
  \io ( w - w\OO) ( u - m)
   \le \| w - w\OO \| \| u - m \|
   \le c \| w-w\OO \|_\alpha \| u-m \|_\beta
   \le \frac12 \| u-m \|_\beta^2 + c \| w-w\oo \|_\alpha^2.
\end{equation}
Then, let us first replace \eqref{co:23} into \eqref{co:21} and then multiply
the resulting relation by a small positive constant and sum the result to \eqref{energy}.
This leads to
\begin{equation}\label{energy:diss}
   \ddt \calE(u) + \kappa \calE(u)
    + \kappa \io | f(u) |
    + \kappa \| w-w\oo \|_\alpha^2 \le c.
\end{equation}
In the next section we will see how the above formal property may be
rigorously used in a framework of an approximation scheme. Here we just
observe that, roughly speaking, the outcome of \eqref{energy:diss}
corresponds to the following a priori regularity properties:
\begin{align}\label{st:11}
  & u \in L^\infty(0,T;V_\beta), \qquad F(u) \in L^\infty(0,T;L^1(\Omega)),\\
 \label{st:12}
  & u_t \in L^2(0,T;V_{-\alpha}), \qquad w-w\oo \in L^2(0,T;V_\alpha),\\
 \label{st:12b}
  & f(u) \in L^1(0,T;L^1(\Omega)).
\end{align}
Note that the initial energy is bounded thanks to condition \eqref{init:beta}.
Notice also that, in deducing
the first property in \eqref{st:11}, we have used the conservation of mass
\eqref{mass} and that the first property
in \eqref{st:12} follows from the second one and from
the properties of the operator $A^\alpha$
(cf., in particular, \eqref{triplet2}).
Moreover, observe that, as a consequence of
the last property in \eqref{st:11}, we obtain the additional a priori information
\begin{equation}\label{st:13}
   u \in L^\infty(0,T;L^\infty(\Omega)).
\end{equation}
In order to recover the full $V_\alpha$-norm of $w$, we proceed as follows:
we go back to \eqref{co:21} and take its square. Straightforward modifications of
\eqref{co:22}-\eqref{co:23} then lead to
\begin{equation}\label{co:21b}
   \| u-m \|_\beta^4
    + \| f(u) \|_{L^1(\Omega)}^2
   \le c + c  \| w-w\OO \|^2_\alpha \| u-m \|_\beta^2,
\end{equation}
whence, integrating in time and using \eqref{st:11}-\eqref{st:12},
we can improve \eqref{st:12b}, namely,
\begin{equation}\label{st:13b}
   f(u) \in L^2(0,T;L^1(\Omega)).
\end{equation}
Integrating \eqref{CH2} over $\Omega$,
we then see that the second property in \eqref{st:12}
can also be improved, that is,
\begin{equation}\label{st:13c}
   w \in L^2(0,T;V_\alpha).
\end{equation}

%%%%%%%%%%%%%%%%%%%%%%%%%%%%%%%%%%%%%%%%%%%%%%%%%%%%%%%%%%%%%%%%%%%%%%%%%%%%%%%%%%

\subsection{Specific estimates}
\label{subsec:apr2}

\medskip
\noindent%
{\bf Entropy estimate.}\ \
We now test \eqref{CH2} with $Au$ and \eqref{CH1}
with $A^{1-\alpha} u$. This gives
\begin{equation}\label{co:14}
  \frac12 \ddt \| u-m \|_{1-\alpha}^2
   + \| u-m \|_{1+\beta}^2
   + ( A u , f(u) )
  = 0.
\end{equation}
Then, exploiting the $\lambda$-monotonicity of $f$, we deduce
\begin{equation}\label{co:14b}
    ( A u , f(u) )
    = \io f'(u) | \nabla u|^2
    \ge - \lambda \| \nabla u \|^2
    \ge - \frac12 \| u - m \|_{1+\beta}^2
   - c \| u - m\|_\beta^2,
\end{equation}
where the last inequality follows from standard Hilbert space interpolation
as $\beta<1<1+\beta$.
Replacing \eqref{co:14b} into \eqref{co:14} and recalling the first \eqref{st:11},
it is not difficult to infer
\begin{equation}\label{st:13d}
   u \in L^\infty(0,T;V_{1-\alpha}) \cap L^2(0,T;V_{1+\beta}),
\end{equation}
provided that $u_0\in V_{1-\alpha}$. Note that, in the setting of
Theorem~\ref{teo:exi1}, i.e.\ for $\alpha+\beta\ge 1$, this condition follows
automatically from the first \eqref{init:beta}; instead, in the setting
of Theorem~\ref{teo:exi2}, and in particular for $\alpha+\beta<1$,
it corresponds to the additional assumption~\eqref{init:beta2}.

\medskip
\noindent%
{\bf Estimate of the singular term [case $\alpha+\beta \ge 1$].}\ \
We provide here a natural (fractional) estimate for the semilinear
term in the case when $\alpha+\beta\ge 1$. In this case, we also do
not need to use the entropy estimate
since the control of the semilinear term can be obtained as follows.

That said, we test \eqref{CH2} with $A^{1-\beta} f(u)$ in such a
way to reconstruct by composition the (nonfractional) operator $A$.
Actually, we find
\begin{equation}\label{co:11a}
  ( A^\beta u, A^{1-\beta} f(u) )
   + ( f(u), A^{1-\beta} f(u) )
   = ( w, A^{1-\beta} f(u) ).
\end{equation}
This allows for exploiting the $\lambda$-monotonicity of $f$. Indeed, we have
\begin{equation}\label{co:11}
   ( A^\beta u, A^{1-\beta} f(u) ) = ( A f(u), u ) =
    \io f'(u) | \nabla u |^2
    \ge -\lambda \| \nabla u \|^2.
\end{equation}
As a consequence, we deduce from \eqref{co:11a} that
\begin{equation}\label{co:12}
  \| f(u) - f(u)\oo\|_{1-\beta}^2
   = ( A^{1-\beta} f(u), f(u) )
   \le \lambda \| \nabla u \|^2
    + ( w , A^{1-\beta} f(u) ),
\end{equation}
where the last term on the \rhs\ can be controlled as follows:
\begin{equation}\label{co:13}
  ( w , A^{1-\beta} f(u) )
   \le \frac12 \| f(u) - f(u)\oo \|_{1-\beta}^2
    + \frac12 \| w-w\oo \|_{1-\beta}^2.
 \end{equation}
Hence, we deduce
\begin{equation}\label{co:12b}
  \| f(u) - f(u)\oo\|_{1-\beta}^2
   \le 2 \lambda \| \nabla u \|^2
    +  \| w-w\oo \|_{1-\beta}^2.
\end{equation}
In order to control the first term on the \rhs, we
test \eqref{CH2} by $A u$ so to deduce
\begin{align}\no
  \| u - u\oo \|_{1 + \beta}^2
   & = - (f(u), A u)
    + (w,A u)\\
 \no
   & \le \lambda \| \nabla u \|^2
    + (A^{\frac\alpha2} w,A^{\frac{2-\alpha}2} u)\\
 \label{co:12c}
   & \le \lambda \| \nabla u \|^2
    + \| w - w\oo \|_\alpha \| u - u\oo \|_{2-\alpha}.
\end{align}
Then, we may notice that, by interpolation,
\begin{equation}\label{co:12new}
  3 \lambda \| \nabla u \|^2
   \le \frac12 \| u - u\oo \|_{1+\beta}^2
   + c \| u - u\oo \|_{\beta}^2.
\end{equation}
Summing \eqref{co:12b} and \eqref{co:12c} and subsequently
using \eqref{co:12new}, we obtain
\begin{equation}\label{co:12bx}
  \| f(u) - f(u)\oo\|_{1-\beta}^2
   + \frac12 \| u - u\oo \|_{1+\beta}^2
  \le \| w-w\oo \|_{1-\beta}^2
    + \| w - w\oo \|_\alpha \| u - u\oo \|_{2-\alpha}
    + c \| u - u\oo \|_{\beta}^2.
\end{equation}
Then, using that $2-\alpha\le 1+\beta$ (because $\alpha+\beta\ge 1$),
we may notice that
\begin{equation}\label{co:12by}
  \| w - w\oo \|_\alpha \| u - u\oo \|_{2-\alpha}
  \le c \| w - w\oo \|_\alpha \| u - u\oo \|_{1+\beta}
  \le \frac14 \| u - u\oo \|_{1+\beta}^2
  + c \| w-w\oo \|_\alpha^2.
\end{equation}
Replacing this into \eqref{co:12bx}
and using that $1-\beta\le \alpha$, we deduce
\begin{equation}\label{co:12bx2}
  \| f(u) - f(u)\oo\|_{1-\beta}^2
   + \frac14 \| u - u\oo \|_{1+\beta}^2
  \le c \big( \| u - u\oo \|_{\beta}^2
   + \| w - w\oo \|_{\alpha}^2 \big).
\end{equation}
Hence, integrating in time and recalling
\eqref{st:13c} and \eqref{st:13d}, we find
\begin{align}\label{st:13e0}
  & u \in L^2(0,T;V_{1+\beta}), \\
 \label{st:13e}
  & f(u) \in L^2(0,T;V_{1-\beta}).
\end{align}
As already noted, we get as a byproduct
the ``entropy regularity'' \eqref{st:13d};
indeed, the first condition in \eqref{st:13d} is simply deduced
from the energy regularity (more specifically, the first
\eqref{st:11}), whereas the second one
corresponds exactly to \eqref{st:13e0}.

\medskip
\noindent%
{\bf Estimate of the singular term [case $\alpha+\beta\le 1$].}\ \
We test \eqref{CH1} with $f(u)$ and \eqref{CH2} with $A^\alpha f(u)$.
This procedure yields
\begin{equation}\label{co:16}
  \ddt \io F(u)
    + (A^{\alpha+\beta} u, f(u) )
   + \| f(u) - f(u)\oo \|_\alpha^2
    = 0.
\end{equation}
The ``elliptic'' term cannot be integrated by parts (unless $\alpha+\beta=1$).
So we move it to the \rhs\ and proceed as
follows:
\begin{equation}\label{co:17}
  - (A^{\alpha+\beta} u, f(u) )
  = -  (A^{\frac{\alpha+2\beta}2} u, A^{\frac\alpha2} f(u) )
    \le \frac12 \| f(u) - f(u)\oo \|_\alpha^2
   + c \| u - u\oo \|_{\alpha+2\beta}^2.
\end{equation}
Then, the first summand on the \rhs\ is absorbed by the corresponding one on
the \lhs\ of \eqref{co:16}. For the second, we may use the outcome \eqref{st:13d} of the
entropy estimate under the condition $\alpha+2\beta \le 1+\beta$,
namely $\alpha+\beta\le 1$, which is then complementary to the case considered
before. Hence, using also \eqref{st:13b}, relation \eqref{co:16}
provides an integrability of the singular term, namely,
\begin{equation}\label{st:13f}
   f(u) \in L^2(0,T;V_\alpha).
\end{equation}
%

%%%%%%%%%%%%%%%%%%%%%%%%%%%%%%%%%%%%%%%%%%%%%%%%%%%%%%%%%%%%%%%%%%%%%%%%%%%%%%%%%%

\subsection{Regularity estimates}
\label{subsec:ap3}

In this part we will sketch a number of additional regularity estimates
by working, for the sake of simplicity, in the interval $(0,T)$.
In principle this would require more smoothness of the initial data
(cf.\ also Remark~\ref{rem:begin}); we will however omit to report
the precise conditions in view of the fact that,
in the next section, these estimates will be adapted so to
obtain instantaneous regularization and asymptotic smoothing
of trajectories via the uniform Gronwall lemma, so
avoiding further conditions on $u_0$.

\medskip

\noindent%
{\bf Second energy estimate.}\ \
We test \eqref{CH1} with $w_t$ and the time derivative of \eqref{CH2} with $u_t$.
Then, being $A^{\alpha/2}$ a self-adjoint operator, we may notice that
\begin{equation}\label{co:15a}
  (A^\alpha w,w_t)
   = \big(A^{\alpha/2} w, (A^{\alpha/2} w)_t\big)
  =  \frac12 \ddt \| w - w\oo \|_{\alpha}^2.
\end{equation}
Hence, similarly with the nonfractional model,
the procedure yields
\begin{equation}\label{co:15}
  \frac12 \ddt \| w-w\oo \|_{\alpha}^2
   + \| u_t \|_{\beta}^2
   = - \io f'(u) u_t^2
    \le \lambda \| u_t \|^2
\end{equation}
(recall that $u_t$ has zero spatial mean).
Using the elementary interpolation property
\begin{equation}\label{co:15x}
  \lambda \| u_t \|^2
   \le \frac12 \| u_t \|_{\beta}^2
   + c \| u_t \|_{-\alpha}^2,
\end{equation}
integrating \eqref{co:15} in time and
recalling estimate \eqref{st:12}, we formally
deduce
\begin{equation}\label{st:21}
   u_t \in L^2(0,T;V_\beta), \qquad
   w - w\oo \in L^\infty(0,T;V_\alpha).
\end{equation}
As noted above, property \eqref{st:21} (and the ones
that follow as well) would require additional smoothness of
$u_0$ in order to hold from the initial time. That said, we
go back to \eqref{co:21b} and notice that, thanks
to the above estimate and to \eqref{st:11}, the \rhs\ is now controlled
uniformly in time. As a consequence, we improve \eqref{st:13b} up to
\begin{equation}\label{st:13f2}
  f(u) \in L^\infty(0,T;L^1(\Omega)).
\end{equation}
In turn, this yields a uniform in time control of $w\oo$.
This fact, combined with \eqref{st:21}, gives
\begin{equation}\label{st:22}
   w \in L^\infty(0,T;V_\alpha).
\end{equation}
Then, from the properties of the operator $A^\alpha$,
we also infer
\begin{equation}\label{st:22b}
   u_t \in L^\infty(0,T;V_{-\alpha}).
\end{equation}

\medskip
\noindent%
{\bf Asymptotic compactness estimate [case $\alpha+\beta\ge 1$].}\ \
In order to improve the regularity of solutions, we
first rewrite the outcome of \eqref{co:12b} by taking
into account the continuous embedding $V_\alpha\subset V_{1-\beta}$:
\begin{equation}\label{co:12b2}
  \| f(u) - f(u)\oo\|_{1-\beta}^2
   \le c \| \nabla u \|^2
    + c \| w-w\oo \|_{\alpha}^2
   \le c_1 \| u-u\oo \|_1^2
    + c \| w-w\oo \|_{\alpha}^2,
 \end{equation}
where $c_1>0$ is a specific computable constant. Then, to control the \rhs,
we also test \eqref{CH2} with $2c_1 A^{1-\beta} u$. This gives
\begin{align}\no
  2 c_1 \| u - u\oo\|_{1}^2
   & = - 2 c_1 ( f(u), A^{1-\beta} u )
    + 2 c_1 ( w, A^{1-\beta} u )\\
 \no
  & \le c \big( \| f(u) - f(u)\oo \|_{1-\beta} + \| w - w\oo \|_{1-\beta} \big)
   \| u - u\oo \|_{1-\beta}\\
 \no
  & \le \frac12 \| f(u) - f(u)\oo \|_{1-\beta}^2 + c \| w - w\oo \|_{\alpha}^2
   + c \| u - u\oo \|_{1-\beta}^2\\
 \label{co:24}
  & \le \frac12 \| f(u) - f(u)\oo \|_{1-\beta}^2 + c \| w - w\oo \|_{\alpha}^2
   + c \| u - u\oo \|_\beta^2
  + \frac{c_1}2 \| u - u\oo \|_{1}^2,
\end{align}
the last inequality following from interpolation. Actually, it may be worth
observing that if $1-\beta\le \beta$ (i.e., $\beta\ge \frac{1}{2}$), then
we may proceed directly and the last term on the \rhs\ does not appear.
Adding \eqref{co:24} and \eqref{co:12b2} together, we obtain
\begin{equation}\label{co:12b3}
  \frac{c_1}2 \| u - u\oo \|_{1}^2
   +\frac12  \| f(u) - f(u)\oo\|_{1-\beta}^2
   \le c \| u - u\oo \|_{\beta}^2
    + c \| w-w\oo \|_{\alpha}^2.
\end{equation}
Then, recalling \eqref{st:11} and \eqref{st:22}, we arrive at
\begin{align}\label{st:13g}
  & f(u) - f(u)\oo \in L^\infty(0,T;V_{1-\beta}),\\
 \label{st:13g2}
  & u \in L^\infty(0,T;V_1).
\end{align}
In particular, combining \eqref{st:13g} with \eqref{st:13f2},
we get
\begin{equation}\label{st:13h}
  f(u) \in L^\infty(0,T;V_{1-\beta}).
\end{equation}
Thus, using elliptic regularity, we infer from \eqref{CH2} that
\begin{equation}\label{st:13hbis}
u\in L^\infty(0,T;V_{1+\beta}).
\end{equation}

\medskip
\noindent%
{\bf Asymptotic compactness estimate [case $\alpha+\beta\le 1$].}\ \
We first recall that, from the entropy
estimate and the second energy estimate, we have
\begin{align}\label{interpo:11}
  & u\in L^\infty(0,T;V_{1-\alpha}) \cap L^2(0,T;V_{1+\beta}),\\
 \label{interpo:12}
  & u_t\in L^\infty(0,T;V_{-\alpha}) \cap L^2(0,T;V_\beta).
\end{align}
Test now \eqref{CH1} with $A^{1-\alpha} u$ and \eqref{CH2} with $A u$.
Then, using the $\lambda$-monotonicity of $f$ and elementary
interpolation, it is not difficult to deduce
\begin{equation}\label{rem:12}
  \| u \|_{1+\beta}^2
   \le \lambda \| u \|_1^2
   - ( u_t,A^{1-\alpha} u)
  \le \frac12 \| u \|_{1+\beta}^2
   + c \| u \|_{-\alpha}^2
   + \| u_t \|_{1-2\alpha-\beta} \| u \|_{1+\beta}.
\end{equation}
Then, performing simple manipulations and using
\eqref{interpo:12}, we infer
\begin{equation}\label{rem:13}
  \| u \|_{1+\beta}
   \le c + c \| u_t \|_{1-2\alpha-\beta}.
\end{equation}
From this point on, we will be assuming $\alpha+\beta<1$,
which is not restrictive as the case $\alpha+\beta=1$
has already been handled. Then, a further interpolation
argument (see \eqref{Vtheta}) yields
\begin{equation}\label{rem:14}
  \| u_t \|_{1-2\alpha-\beta}
   \le c \| u_t \|_{-\alpha}^{\frac{2\alpha+2\beta-1}{\alpha+\beta}}
     \| u_t \|_{\beta}^{\frac{1-\alpha-\beta}{\alpha+\beta}}.
\end{equation}
Hence, using \eqref{interpo:12} once more, it is not
difficult to deduce
\begin{equation}\label{rem:15}
  \| u \|_{1+\beta}^{\frac{2(\alpha+\beta)}{1-\alpha-\beta}}
   \le c + c \| u_t \|_{\beta}^2,
\end{equation}
and, consequently,
\begin{equation}\label{rem:16}
  u \in L^{\frac{2(\alpha+\beta)}{1-\alpha-\beta}}(0,T;V_{1+\beta}).
\end{equation}
Comparing this property with the second of \eqref{interpo:11}
we notice that we obtain an improvement of the summability in
time when $\alpha+\beta>1/2$. Indeed, for $\alpha+\beta=1/2$,
one has $\frac{2(\alpha+\beta)}{1-\alpha-\beta}=2$ so that
\eqref{rem:16} coincides with the second \eqref{interpo:11}.
Note also that, {\sl formally}\/ taking $\alpha+\beta=1$
in the above relation, we get
$\frac{2(\alpha+\beta)}{1-\alpha-\beta}\sim \infty$;
namely, we retrieve the last of \eqref{u:12}.

At this point, we need to interpolate a bit more carefully
between \eqref{interpo:11} and \eqref{rem:16} in order to determine
the highest value $\sigma$ such that
\begin{equation}\label{rem:16b}
  H^1(0,T;V_\beta) \cap L^{\frac{2(\alpha+\beta)}{1-\alpha-\beta}}(0,T;V_{1+\beta})
   \subset L^\infty(0,T;V_\sigma).
\end{equation}
Then, setting for notational simplicitly
$P=\frac{2(\alpha+\beta)}{1-\alpha-\beta}$ and
applying complex interpolation (see, in particular,
\cite[Cor.~14.7.13]{HyNVW3}), we obtain that,
for every $\theta\in(0,1)$,
\begin{equation}\label{lions:11}
  \big(L^P(0,T;V_{1+\beta}),H^1(0,T;V_\beta)\big)_{\theta}
   = H^{\theta,P_\theta}(0,T;V_{1+\beta-\theta}),
   \quext{where }\,\frac1{P_\theta} = \frac{1-\theta}P + \frac\theta2,
\end{equation}
and where, $X$ being a given Banach space, we have denoted by
$H^{\theta,P_\theta}(0,T;X)$ the $X$-valued
Bessel potential space obtained by the complex interpolation procedure
(see, e.g., \cite[Chap.~5]{HyNVW1} for the definition).
It is worth pointing out once more that $V_{1+\beta}$ and
$V_\beta$ are closed subspaces of the Sobolev spaces
$H^{1+\beta}(\Omega)$ and $H^{\beta}(\Omega)$, respectively.
Hence, their complex interpolation $(V_{1+\beta},V_\beta)_\theta$
turns out to give back $V_{1+\beta-\theta}$.

Considering now the behavior with respect to the time variable,
we observe that, in order to have $H^{\theta,P_\theta}\subset L^\infty$ in dimension one,
$\theta$ must be chosen so that $\theta P_\theta>1$, or, equivalently,
$\theta>2/(P+2)$, which corresponds to $\theta>1-\alpha-\beta$.
Then, to optimize the spatial regularity in the \rhs\
of \eqref{lions:11}, we readily see that $\theta$ has to be taken
as close as possible to
$2/(P+2)=1-\alpha-\beta$ (but strictly larger),
which corresponds to having $\sigma=1+\beta-\theta$
as close as possible to $\alpha+2\beta$ (but strictly
smaller). We may incidentally notice that
the procedure yields, more precisely,
\begin{equation}\label{lions:12}
  H^1(0,T;V_\beta) \cap L^{\frac{2(\alpha+\beta)}{1-\alpha-\beta}}(0,T;V_{1+\beta})
   \subset C^0([0,T];V_\sigma)\quext{for every }\,\sigma\in[0,\alpha+2\beta).
\end{equation}
In other words, we have obtained the regularity corresponding to
the third of~\eqref{u:22}.

%%%%%%%%%%%%%%%%%%%%%%%%%%%%%%%%%%%%%%%%%%%%%%%%%%%%%%%%%%%%%%%%%%%%%%%%%%%%%%%%%%

\section{Proof of the main results}
\label{sec:proof}

%%%%%%%%%%%%%%%%%%%%%%%%%%%%%%%%%%%%%%%%%%%%%%%%%%%%%%%%%%%%%%%%%%%%%%%%%%%%%%%%%%

\subsection{Approximation, passage to the limit, and well-posedness}
\label{subsec:appro}

We sketch here an approximation scheme for system
\eqref{CH1}-\eqref{CH2}, compatible with the a-priori estimates
performed so far, leaving to the reader most details of
its actual implementation. As a relevant mathematical difficulty
is represented by occurrence of the singular function $f$ (or,
more precisely, of its monotone part $f_0$), we
smooth it out by replacing it with its Yosida approximation
$f_n$ of index $n^{-1}$. Referring to~\cite{Br} for the theoretical
background, we just recall here that $f_n$ is (at least) globally
Lipschitz continuous over the whole real line, with Lipschitz
constant behaving like $n$. Moreover, as $n\nearrow\infty$,
$f_n$ converges to $f_0$ in a proper sense (to be precise,
in the sense of graph-convergence of maximal monotone
operators, see below for more details).

Using this choice, we then replace \eqref{CH1}-\eqref{CH2}
with the regularized system (recall also \eqref{defi:fF})
\begin{align}\label{CH1n}
  & u\nnt + A^\alpha w_n = 0,\\
 \label{CH2n}
  & w_n = A^\beta u_n + f_n(u_n)-\lambda u_n.
\end{align}
In order to prove at least local in time existence for the above
system (complemented by the initial conditions), one may proceed
in several ways. For instance, following the lines of
\cite[Sec.~5]{CGS1}, existence of weak solutions could
be proved by means of a time-discretization scheme. Alternatively,
the spectral nature of the fractional elliptic operators
may suggest the use of a Faedo-Galerkin discretization scheme,
as also done in \cite{AM1,AM2}. Following this approach,
we now give some brief details of the procedure.
First of all, we may take $\{e_m\}_{m\in\NN}$ as the set
of the eigenfunctions of the (nonfractional) operator $A$;
namely, one has $A e_m = \ell_m e_m$, where $\ell_m$ is the
corresponding eigenvalue. In this way
(see \cite{CGS1} for details), it turns out that
$A^s e_m = \ell_m^s e_m$ for every $s>0$; hence, $\{e_m\}$
also constitutes a basis of eigenvectors of the fractional
operators $A^\alpha,A^\beta$. Setting $V_m:=\spa\{e_1,\dots,e_m\}$,
system \eqref{CH1n}-\eqref{CH2n} can then be projected on the
finite dimensional subspace $V_m$ by setting
\begin{equation}\label{galer:11}
  u_{n,m}(x,t) := \sum_{k=1}^m a_{n,k}(t) e_k(x), \qquad
  w_{n,m}(x,t) := \sum_{k=1}^m b_{n,k}(t) e_k(x).
\end{equation}
Then, the global Lipschitz continuity of $f_n$ implies that the
composition operator
\begin{equation}\label{galer:12}
  u_{n,m}\mapsto f_n(u_{n,m})
    = f_n\Big(\sum_{k=1}^m a_{n,k}(t) e_k(x)\Big)
\end{equation}
can be interpreted as a Lipschitz continuous operator acting
on the vector $\{a_{n,k}\}_{k=1,\dots,m}$ of the coefficients.
In particular, this allows for applying the Cauchy-Peano theorem
for ODEs to the discrete version of system \eqref{CH1}-\eqref{CH2}
so obtaining, at least, a local in time solution.

Now, it is not difficult to verify that all the a priori estimates
performed in the previous section can be rigorously justified at
the discretized (Faedo-Galerkin) level, exactly as happens for
the standard (non-fractional) version of the Cahn-Hilliard equation.
In particular it is clear that, by construction,
all the operators $A^s$, $s>0$, used in the estimates
are fully compatible with the choice of the discrete spaces $V_m$.
Probably, the only passage that deserves some additional
word of explanation is the procedure carried out in
\eqref{co:15a}-\eqref{co:15}. Indeed, while it is apparent that
the vectors $a_{n,k}$ of the time-dependent coefficients of $u_{n,m}$
are at least locally $C^{1,1}$ (hence we may in principle differentiate
them in time), the same does not necessarily hold for
the coefficients $b_{n,k}$ of $w_{n,m}$, as they depend
on the $a_{n,k}$ as prescribed by the discrete version of \eqref{CH2n},
which, in turn, accounts for the operator in \eqref{galer:12},
which is only Lipschitz continuous. For this reason, the coefficients
$b_{n,k}$ are expected to depend on $t$ only in a locally
$C^{0,1}$ way. To fix this issue, there are at least two
viable options, both of which are rather standard
(and, as already observed, they work exaclty as
for the nonfractional version of the system).
As a first option, one could derive
the analogue of \eqref{co:15a} by using difference quotients
(in place of the time derivative) and then taking the limit
(with respect to the time discretization parameter) in
the resulting estimate. A second, and likely simpler,
possibility, consists in considering an approximation
$f_n$ of the singular term which is smoother
than the Yosida regularization. For our
purpose, the $C^{1,1}$-regularity should suffice; however,
using mollifiers, one could easily construct approximating
sequences $\{f_n\}$ that lie in $C^\infty$.
It may be worth observing that the key
property needed for passing to the limit in the
term $f_n(u_n)$ (and, more precisely, to identify
its limit as $f_0(u_0)$) consists in the so-called
{\sl graph convergence}\/ $f_n\to f_0$
(see, e.g., \cite[Def.~3.58 and Prop.~3.59]{At}
for details), which is satisfied in particular by the
Yosida approximation, but is readily checked to hold
for any approximating sequence $\{f_n\}$
such that the antiderivatives $F_n(s):=\int_0^s f_n(r)\,\dir$
converge to $F_0(s)$ monotonically
(cf.~\cite[Thm.~3.20]{At}) for every $s\in \dom F_0$,
a condition which holds for the Moreau-Yosida
regularization and is easily checked to be preserved
by mollification.

Then, working on the approximate system and using the analogue
of \eqref{co:15x}, it is easy to obtain the following approximate
version of \eqref{co:15}:

\begin{equation}\label{co:15:2}
  \frac12 \ddt \| w_{n,m} - (w_{n,m}) \oo \|_{\alpha}^2
   + \frac12 \| \de_t u_{n,m} \|_{\beta}^2
   \le c \| \de_t u_{n,m}  \|_{-\alpha}^2,
\end{equation}
where $(u_{n,m},w_{n,m})$ is the discretized solution.
The above allows for applying the uniform Gr\"onwall lemma
at the approximate level. The resulting uniform estimate
will be then preserved in the limit in view of standard
weak semicontinuity arguments.

With the ``discrete'' version of the a priori estimates at
disposal, to get back the ``original'' system
\eqref{CH1}-\eqref{CH2}, a two-step limit procedure needs to be
carried out, by letting first the discretization parameter $m$,
and then the Yosida-regularization parameter $n$, go to infinity.
It is worth pointing out that,
as all the a priori bounds have
a global character, thanks to standard extension argument
it will turn out that, already after taking the limit $m\nearrow\infty$
in the Faedo-Galerkin scheme, the resulting family of solutions
$(u_n,v_n)$ to system \eqref{CH1n}-\eqref{CH2n},
depending on the remaining regularization parameter
$n$, will be defined over the whole $[0,T]$.
That said, for the sake of brevity, we skip the passage to
the limit with respect of $m$, and we just sketch some basic point
of the limit procedure $n\nearrow\infty$.
%in fact with
%no restriction on the magnitude of $T$, which is also what
%allows us to investigate the long-time behavior of trajectories.

\smallskip

Considering first the case $\alpha+\beta\ge 1$, we observe that
the control from below of the semilinear term given in \eqref{co:22}
also works if $f_0$ is replaced by $f_n$.
Then, we can take advantage of the mass conservation
estimate \eqref{mass} and of the dissipative energy
estimate \eqref{energy:diss} (more precisely they arise as
limits of the corresponding estimates performed at the
Faedo-Galerkin level), whereas we can skip the ``Entropy estimate'',
which is not needed in this case, and go directly to
the ``Estimate of the singular term [case $\alpha+\beta\ge 1$]'',
which can be repeated with no significant variations even
if $f_0$ is replaced by $f_n$. As a consequence, we obtain
a number of a priori bounds, all of which are independent
of the regularization parameter $n$, corresponding to
the regularity properties \eqref{st:11}-\eqref{st:12b}, \eqref{st:13},
\eqref{st:13b}-\eqref{st:13c}, \eqref{st:13e0}, \eqref{st:13e}.
In particular, also applying the Aubin-Lions lemma, it is readily
seen that, for a nonrelabelled subsequence of $n\nearrow\infty$,
there holds
\begin{align}\label{lim:11}
  & u_n \to u \quext{weakly star in }\,
   H^1(0,T;V_{-\alpha}) \cap L^\infty(0,T;V_\beta) \cap L^2(0,T;V_{1+\beta}),\\
 \label{lim:12}
  & u_n \to u \quext{strongly in }\,
   C^0([0,T];H) \cap L^2(0,T;V),\\
 \label{lim:13}
  & w_n \to w \quext{weakly in }\,
   L^2(0,T;V_{\alpha}),\\
 \label{lim:14}
  & f_0(u_n) \to \xi \quext{weakly in }\,
   L^2(0,T;V_{1-\beta}),
\end{align}
for some limit function $\xi$. Then,
\eqref{lim:12}, \eqref{lim:14} and the maximal monotonicity
(in $H$) of the operator associated to the function $f_0$
imply the identification $\xi=f_0(u)$ almost everywhere
in $\Omega\times(0,T)$. As $f_0$ is the only
nonlinear term occurring in \eqref{CH1}-\eqref{CH2},
passing to the limit $n\nearrow\infty$ in
\eqref{CH1n}-\eqref{CH2n} involves no further
difficulty, whence the proof of existence is concluded
for $\alpha+\beta\ge 1$.

\medskip

Coming now to the case $\alpha+\beta\le 1$, the argument works
similarly with before with the following variations: we now use \eqref{mass},
the ``Energy estimate'', the ``Entropy estimate'', and the ``Estimate of the singular
term [case $\alpha+\beta\le 1$]''. The outcome of the estimates
is similar, but now, as we integrate \eqref{co:14} in time,
we need to take advantage of the improved regularity
\eqref{init:beta2} of the initial datum. As a consequence,
\eqref{lim:11} is now modified as follows
\begin{equation}\label{lim:11b}
  u_n \to u \quext{weakly star in }\,
   H^1(0,T;V_{-\alpha}) \cap L^\infty(0,T;V_{1-\alpha}) \cap L^2(0,T;V_{1+\beta}).
\end{equation}
This, of course, still implies \eqref{lim:12}. Next, \eqref{lim:13} is still
satisfied, while, on account of \eqref{st:13f}, \eqref{lim:14} is
now replaced by
\begin{equation}\label{lim:14b}
  f_0(u_n) \to \xi \quext{weakly in }\,
   L^2(0,T;V_{\alpha}).
\end{equation}
The identification $\xi=f_0(u)$ is obtained exactly as before,
and the rest of the existence proof does not involve any further
variation.

\medskip

The next step in the proof of Theorems~\ref{teo:exi1},
\ref{teo:exi2}, is concerned with
uniqueness. This is, however, a very standard
issue, which was already observed in \cite{CGS1}. Actually, if one
takes a couple of solutions $(u_1,w_1)$, $(u_2,w_2)$ emanating
from the same initial datum, setting $(u,w):=(u_1,w_1)-(u_2,w_2)$
one can consider the difference system
\begin{align}\label{CH1d}
   & u_t + A^\alpha w = 0,\\
 \label{CH2d}
  & w = A^\beta u + f_0(u_1) - f_0(u_2) - \lambda u,
\end{align}
and, exploiting the monotonicity of $f_0$, a contractive estimate
is readily obtained by testing \eqref{CH1d} by $A^{-\alpha} u$
(recall that $u$ has zero mean value) and \eqref{CH2d} by $u$.
Indeed, it is easy to check that both test functions are admissible in
terms of regularity. The remaining details are left to the reader.
We note in particular that, as $f_0$ is a single-valued operator,
the uniqueness of $u$ also implies that of $w$.

%%%%%%%%%%%%%%%%%%%%%%%%%%%%%%%%%%%%%%%%%%%%%%%%%%%%%%%%%%%%%%%%%%%%%%%%%%%%%%%%%%

\subsection{Proof of the energy equality}
\label{subsec:eneq}

In this part we detail the proof of \eqref{en:eq}, noting that
the argument works, with no need of any variation, both in
the regularity setting of Theorem~\ref{teo:exi1} and in that
of Theorem~\ref{teo:exi2}. We will basically follow the
lines of the proof of \cite[Lemma~4.1]{RS}; however, here
the fractional setting gives rise to some additional complication.

To introduce our argument, we first observe that, setting
$\eta:= w + \lambda u$, then there holds (at least)
\begin{equation}\label{eq:11}
  u \in H^1(0,T;V_{-\alpha}) \cap L^2(0,T;V_{\alpha}), \qquad
  \eta \in L^2(0,T;V_\alpha).
\end{equation}
Indeed, in the regularity setting of Theorem~\ref{teo:exi1},
the above follows from~\eqref{u:11}, \eqref{w:11}, whereas
in the case of Theorem~\ref{teo:exi2} the corresponding
relations \eqref{u:21}, \eqref{w:21} are used. Moreover,
in both cases, we used that $V_{1+\beta}\subset V_{\alpha}$.
We also notice that $\eta$ satisfies (at least as an
equality in $H$) the equation
\begin{equation}\label{eq:11b}
  \eta = A^\beta u + f_0(u) \quext{a.e.~in }\,(0,T).
\end{equation}
Now, in a sense, it seems natural to adapt \cite[Lemma~4.1]{RS}
by using here the Hilbert triplet
$V_\alpha \subset H \subset V_{-\alpha}$ so to generalize the
case $\alpha=1$ considered there. We then observe that
the scalar product of $V_\alpha$ corresponding to the
norm~\eqref{norm:s} is given by
\begin{equation}\label{eq:12}
   (\!( v,z )\!)_\alpha = v\oo z\oo
    + \big( A^{\alpha/2} (v-v\oo), A^{\alpha/2} (z-z\oo) \big),
   \quext{for every }\,v,z\in V_\alpha,
\end{equation}
where the spatial means $v\oo,z\oo$ may be omitted
{\sl limited to the second summand}. Then, if
$\calR_\alpha : V_\alpha \to V_{-\alpha}$ denotes
the Riesz operator, we have
\begin{equation}\label{eq:13}
  v\oo z\oo + \big( A^{\alpha/2} (v-v\oo), A^{\alpha/2} (z-z\oo) \big)
  = (\!( v,z )\!)_\alpha
  = \duav{\calR_\alpha v, z }_\alpha
  = ( \calR_\alpha v, z ),
\end{equation}
for all couples $v,z\in V_\alpha$ such that $\calR_\alpha v \in H$,
where the last equality is based on the fact that, as we consider
$(V_\alpha,H,V_{-\alpha})$ as a Hilbert triplet, $H$ is identified
to its topological dual and interpreted as a (dense)
subspace of $V_{-\alpha}$. Then, the dual scalar product in
$V_{-\alpha}$ is naturally expressed as
\begin{equation}\label{eq:dual}
 (\!( \xi, \eta ) \! )_{-\alpha} := \duav{\xi, \calR_{\alpha}^{-1} \eta }_\alpha
  = \duav{\eta, \calR_{\alpha}^{-1} \xi }_\alpha,
  \quext{for every }\,\xi,\eta\in V_{-\alpha}.
\end{equation}
Comparing terms, one then has the explicit
expression
\begin{equation}\label{eq:14}
 \calR_\alpha v
  = \frac1{|\Omega|} v\oo + A^{\alpha} (v - v\oo).
\end{equation}
That said, we introduce the convex functional (corresponding
to the ``convex part'' of the energy $\calE$)
\begin{equation}\label{eq:15}
  J:H \to [0,+\infty], \qquad
   J(u):= \frac12 \| u - u\oo \|_\beta^2 + \io F_0(u),
\end{equation}
whose domain is naturally given by those elements $u\in V_\beta$
such that $F_0(u)\in L^1(\Omega)$. Then, using the definition of
subdifferential (with respect to the scalar product of $H$),
it is easy to verify that relation \eqref{eq:11b} implies in
particular that
\begin{equation}\label{eq:11c}
  \eta \in \de J(u) \quext{a.e.~in }\,(0,T).
\end{equation}
Note that, differently from the nonfractional case, giving a complete
characterization of the subdifferential $\de J$ may be delicate since
the monotone operators $u \mapsto A^\beta u$ and $u\mapsto f_0(u)$
do not satisfy the ``angle condition'' mentioned in the introduction.
Nevertheless, for what follows, it is sufficient to know that, if
$u,\eta$ comply with \eqref{eq:11}-\eqref{eq:11b},
then they also comply with
\eqref{eq:11c}, which, as said, is obtained by a straighforward application
of the definition of subdifferential.

To proceed, as in \cite{RS}, we extend the functional $J$ to the whole
space $V_{-\alpha}$ by setting
\begin{equation}\label{eq:16}
  J_*(v) := \begin{cases}
               J(v) ~~~\text{if }\,v\in H,\\
               +\infty ~~~\text{if }\,v\in V_{-\alpha}\setminus H.
            \end{cases}
\end{equation}
Then, as $J$ is $H$-coercive (cf.~\cite[(4.23)]{RS}), it is immediate to
check that the extended functional $J_*$ is convex and lower semicontinuous
on $V_{-\alpha}$. Moreover, from \eqref{eq:11c} one has
\begin{equation}\label{eq:11c2}
  J_*(z) - J_*(u)
    = J(z) - J(u) \ge ( \eta , z - u )
    = (\!( R_\alpha \eta, z - u )\!)_{-\alpha},  \quext{a.e.~in }\,(0,T),
\end{equation}
for every $z\in D(J)=D(J_*)$. As a consequence, the function
$R_\alpha \eta$, which belongs to $L^2(0,T;V_{-\alpha})$ due to
the last \eqref{eq:11}, is, for almost any~$t\in(0,T)$, an element
of $\de_* J_*(u(t))$, i.e., of the subdifferential of the functional
$J_*$ with respect to the scalar product of $V_{-\alpha}$,
evaluated at $u(t)$. Applying \cite[Lemma~3.3, p.~73]{Br},
we then obtain that the function $t\mapsto J_*(u(t))$
(which obviously coincides with $t\mapsto J(u(t))$ as $u$
takes values in $H$) is absolutely continuous and,
almost everywhere~in $(0,T)$, there holds
\begin{equation}\label{eq:18a}
  \duav{u_t,\eta}_\alpha
  = (\!( u_t, R_\alpha \eta )\!)_{-\alpha}
  = \ddt J_*(u) = \ddt J(u).
\end{equation}
It is readily seen that this implies the validity
of the energy equality; indeed, the nonconvex part of the energy is managed by
observing the straightforward relation (here we use once
more that $u\in L^2(0,T;V_{1+\beta})\subset L^2(0,T;V_{\alpha})$)
\begin{equation}\label{eq:17}
  \duav{ u_t,\lambda u }_\alpha
   = \frac\lambda2 \ddt \| u \|^2.
\end{equation}
Combining \eqref{eq:18a} and \eqref{eq:17}
there follows that
\begin{equation}\label{eq:18}
  \ddt J(u) = \duav{u_t,\eta}_\alpha
   = \duav{u_t,w} + \frac\lambda2 \ddt \| u \|^2.
\end{equation}
Rearranging, recalling \eqref{eq:15}, and using \eqref{CH1},
we then conclude that
\begin{equation}\label{eq:19}
  \ddt \Big(  \frac12 \| u - u\oo \|_\beta^2 + \io F(u) \Big)
   = \duav{u_t,w}_\alpha = - \| w - w\oo \|_\alpha^2,
\end{equation}
almost everywhere in $(0,T)$, which immediately
implies \eqref{en:eq} after integration
in time.

%%%%%%%%%%%%%%%%%%%%%%%%%%%%%%%%%%%%%%%%%%%%%%%%%%%%%%%%%%%%%%%%%%%%%%%%%%%%%%%%%%

\subsection{Dissipativity, asymptotic compactness, and the global attractor}
\label{subsec:asy}

\noindent%
{\bf Proofs of Theorems~\ref{teo:rego1} and \ref{teo:large1}.}~~%
It is convenient to address the two proofs together as the
smoothing properties \eqref{u:12}-\eqref{f:12}, if written
as ``quantitative'' estimates, are also pivotal for the construction
of the global attractor. For simplicity, we will perform the
proof by working directly on the ``limit'' solution $u$.
It is clear that the argument could be rather performed
at the approximate level, i.e., working on
\eqref{CH1n}-\eqref{CH2n}, or even at the time-discrete
level as in \cite{CGS1}, and then passing to the limit. As
all the resulting estimates are uniform with respect to the
regularization parameter $n$, we prefer to write them
directly for the limit $u$.
That said, we first address the
dissipativity issue, which is based on estimate
\eqref{energy:diss}. Thanks to the comparison principle
for ODEs, its outcome can be expressed as
\begin{equation}\label{co:61}
  \calE(t) \le \calE_0 e^{-\kappa t}
   + \frac{c}\kappa, \quext{for all }\,t\geq 0,
\end{equation}
where, for notational brevity, we have written
$\calE(t) = \calE(u(t))$, and correspondingly
$\calE_0=\calE(0)$ denotes the ``initial energy''.
Then, observing that, thanks to \eqref{norm:s} and \eqref{def:E},
\begin{equation}\label{co:62}
  \| u(t) \|_\beta^2
   \le m^2 + 2 \calE(t), \quext{for all }\,t\geq 0,
\end{equation}
and that
\begin{equation}\label{co:63}
  F(r) \le F_0(r) \le F(r) + \lambda,
   \quext{for every }\,r\in[-1,1],
\end{equation}
it is clear that, from \eqref{co:61}, there follows the
existence of an absorbing set with respect to the
metric $\dist_\beta$.

Next, we point out that, integrating \eqref{energy:diss}
over a generic interval of the form $(t,t+1)$, $t\ge 0$,
and using \eqref{co:61}, there follows
\begin{equation}\label{co:64}
  \kappa\int_t^{t+1} \big( \| f(u) \|_{L^1(\Omega)}
    + \| w-w\oo \|_\alpha^2 \big)
    \le \calE_0 e^{-\kappa t} + c.
\end{equation}
Properly adapting the argument in the last part of
Subsection~\ref{subsec:apr1},
it is then not difficult to deduce
\begin{equation}\label{co:65}
  \int_t^{t+1} \big( \| f(u) \|_{L^1(\Omega)}^2
    + \| w \|_\alpha^2 + \| u_t \|_{-\alpha}^2 \big)
    \le Q(\calE_0) e^{-\kappa t} + c.
\end{equation}
Here and below, $Q:[0,\infty)\to [0,\infty)$ denotes
a computable function, continuous and monotone
in each of its arguments, whose expression
only depends on the fixed parameters of the system, but is
independent of the initial data and of time.
Then, integration of \eqref{co:12bx2} over
the interval $(t,t+1)$ gives also
\begin{equation}\label{co:66}
  \int_t^{t+1} \big( \| u \|_{1+\beta}^2
    + \| f(u) \|_{1-\beta}^2 \big)
    \le Q(\calE_0) e^{-\kappa t} + c,
\end{equation}
where have also used the fact that the mean value of $u$
is conserved and that of $f(u)$ is controlled thanks to
\eqref{co:65}.

\medskip

Next, in order to obtain a regularization estimate, we
go back to relations \eqref{co:15}-\eqref{co:15x}, from
which we obtain
\begin{equation}\label{co:15y}
  \frac12 \ddt \| w-w\oo \|_{\alpha}^2
   + \frac12\| u_t \|_{\beta}^2
   \le c \| u_t \|_{-\alpha}^2.
\end{equation}
The above relation can be used as a starting point to
obtain both instantaneous regularity and asymptotic
compactness. Indeed, applying the uniform Gronwall
lemma (see \cite[Lemma~III.1.1]{Te}),
we deduce
\begin{equation}\label{bd:1a}
  \| (w-w\oo)(t) \|_{\alpha}^2 \le Q(\calE_0,\tau^{-1}),
  \quext{for any }\,t\ge \tau>0,
\end{equation}
which corresponds to a quantitative version of \eqref{w:12}.
The properties of $A^\alpha$ then also give
\begin{equation}\label{bd:1a2}
  \| u_t(t) \|_{-\alpha}^2 \le Q(\calE_0,\tau^{-1}),
  \quext{for any }\,t\ge \tau>0,
\end{equation}
i.e.~the first of \eqref{u:12}. From the above, recalling \eqref{co:21b},
we infer
\begin{equation}\label{bd:1b}
  \| w(t) \|_{\alpha} + \| f(u(t)) \|_{L^1(\Omega)} \le Q(\calE_0,\tau^{-1}),
  \quext{for any }\,t\ge \tau>0.
\end{equation}
This implies \eqref{w:12}. Moreover, combining it
with \eqref{co:12b3}, we find
\begin{equation}\label{bd:1c}
  \| f(u(t)) \|_{1-\beta} \le Q(\calE_0,\tau^{-1}),
  \quext{for any }\,t\ge \tau>0,
\end{equation}
i.e.~\eqref{f:12}. Applying elliptic regularity in \eqref{CH2},
we then deduce the
quantitative version of \eqref{st:13hbis}, namely
\begin{equation}\label{bd:1d}
  \| u(t) \|_{1+\beta} \le Q(\calE_0,\tau^{-1}),
  \quext{for any }\,t\ge \tau>0.
\end{equation}
The above actually corresponds to the last of \eqref{u:12}.
Finally, integration of \eqref{co:15y} (over $[\tau,\tau+1]$ for
$\tau>0$) gives the second of \eqref{u:12}, which concludes
the proof of Theorem~\ref{teo:rego1}.

To prove asymptotic compactness, let us now consider the bundle
of solutions originating from a metric bounded set $B$ of initial data
and let us denote by $T_0>0$ (depending only on the metric ``radius''
of $B$) the ``entering time'' of these trajectories
into the absorbing set $\calB_0$; namely, one has
$\Sigma(t) B\subset \calB_0$ for every $t\ge T_0$. Then,
``restarting'' the estimates \eqref{co:15y}-\eqref{bd:1d}
from $T_0$ and subsequently choosing, e.g., $\tau=1$, we can find
a compact absorbing set $\calB_1$
for the dynamical system $(\calX_\beta^m,\Sigma(t))$.
More precisely, conditions \eqref{bd:1c} and \eqref{bd:1d}
correspond exactly to \eqref{smooth:1}.

Finally, the closedness of $\Sigma(t)$ can be easily derived
using the continuous dependence estimate \cite[Thm.~2.6, Rem.~2.7]{CGS1}.
Thus, the existence of the global attractor follows from \cite[Thm.~2]{PZ}.
This finishes the proof of Theorem~\ref{teo:large1}.

\bigskip

\noindent%
{\bf Proofs of Theorems~\ref{teo:rego2} and \ref{teo:large2}.}~~%
Let us assume now $\alpha+\beta\le 1$. The main ingredient for proving
dissipativity is still inequality \eqref{energy:diss}.
However, it is now convenient to add the ``entropy''
inequality \eqref{co:14} multiplied by a ``small'' constant
$\epsilon>0$. Using also \eqref{co:14b}, we then obtain
\begin{align}\no
  & \ddt \Big( \calE(u) + \frac\epsilon2 \| u-m \|_{1-\alpha}^2 \Big)
   + \kappa \calE(u)
   + \frac\epsilon2 \| u-m \|_{1+\beta}^2\\
 \label{co:71}
  & \qquad\qquad
   + \kappa \io | f(u) |
   + \kappa \| w-w\oo \|_\alpha^2
  \le c + c\epsilon \| u-m \|_{\beta}^2,
\end{align}
where $\kappa$ is as in \eqref{energy:diss} and the last constant $c$
is as in \eqref{co:14b}. Then, recalling once more the expression \eqref{def:E}
of the energy functional, we can take $\epsilon\le \kappa/(4c)$
and define the new functional
\begin{equation}\label{def:F}
  \calF(u) = \frac12 \| u-m \|_\beta^2 + \io F(u)
  + \frac\epsilon2 \| u-m \|_{1-\alpha}^2.
\end{equation}
Then, using that $\beta\leq 1 - \alpha$,
we infer from \eqref{co:71} that, for possibly new values of $\kappa,c$,
there holds
\begin{equation}\label{energy:diss2}
  \ddt \calF(u) + \kappa \calF(u)
   + \kappa\epsilon \| u-m \|_{1+\beta}^2
   + \kappa \io | f(u) |
   + \kappa \| w-w\oo \|_\alpha^2 \le c.
\end{equation}
The structure of the modified energy functional provides
the existence of a metric-bounded absorbing set $\calB_0$
in the phase space $\calX^m_{1-\alpha}$.
Moreover, thanks to the ``entropy''
contribution, we also directly obtain (compare with \eqref{co:66})
\begin{equation}\label{co:66b}
  \int_t^{t+1} \| u \|_{1+\beta}^2
    \le Q(\calF_0) e^{-\kappa t} + c,
\end{equation}
where, obviously, $\calF_0=\calF(u_0)$.
To complete the information on dissipativity, it remains to prove an
estimate of the singular term. To this aim, we go back to \eqref{co:16}.
Using also \eqref{co:17} and the fact $\alpha+2\beta \le 1+\beta$,
we then deduce
\begin{equation}\label{co:16c}
  \ddt \io F(u)
    +\frac12 \| f(u) - f(u)\oo \|_\alpha^2
    \le c \| u - u\oo \|_{1+\beta}^2,
\end{equation}
so that, integrating over $(t,t+1)$ and using the previous estimates
(in particular, as in the previous case, the spatial mean of $f(u)$ is already under
control), we arrive at
\begin{equation}\label{co:72}
  \int_t^{t+1} \| f(u) \|_\alpha^2
   \le Q(\calF_0) e^{-\kappa t} + c.
\end{equation}
To complete the proof, we need to prove uniform time regularization
and asymptotic compactness, and we will proceed along the same scheme
used in the case $\alpha+\beta\ge 1$. First of all,
we notice that \eqref{co:15}-\eqref{co:15x}
still imply \eqref{co:15y}, from which we obtain the analogue
of \eqref{bd:1a}-\eqref{bd:1b}. These relations, combined with
integration in time of \eqref{co:15y}
over $(t,t+1)$, where $t\ge \tau>0$,
imply, similarly as before, the first two regularity
conditions in \eqref{u:22} and condition \eqref{w:22}.

To complete the argument, we need to adapt the procedure
performed at the end of Subsection~\ref{subsec:ap3}. To this
aim, we observe that, if $t\ge \tau>0$, from \eqref{co:66b}
and \eqref{co:15}-\eqref{co:15x} one gets the quantitative
version of \eqref{interpo:11}-\eqref{interpo:12}, namely
\begin{align}\label{interpo:11c}
  & \| u \|_{L^\infty(t,t+1;V_{1-\alpha})}
   + \| u \|_{L^2(t,t+1;V_{1+\beta})}
   \le Q(\calF_0,\tau^{-1}),\\
 \label{interpo:12c}
   & \| u_t \|_{L^\infty(t,t+1;V_{-\alpha})}
   + \| u_t \|_{L^2(t,t+1;V_{\beta})}
   \le Q(\calF_0,\tau^{-1}).
\end{align}
Note, in particular, that the first of \eqref{interpo:11c} is
due to the occurrence of the last term in $\calF$
(cf.~\eqref{def:F}).
With the above relations at disposal, one can proceed
as in the last part of Subsection~\ref{subsec:ap3}, but
working on the generic time interval $(t,t+1)$,
where $t\ge\tau >0$, so to obtain, first of all, the
quantitative version of \eqref{rem:16}, and then,
repeating the interpolation argument in \eqref{lions:12},
\begin{equation}\label{asy:21}
   \| u \|_{C^0([t,t+1];V_{\sigma})}
   \le Q\big(\calF_0,\tau^{-1},(\alpha+2\beta-\sigma)^{-1}\big),
\end{equation}
for every $t\ge\tau>0$ and every $\sigma\in[0,\alpha+2\beta)$ (cf. the last of \eqref{u:22}).
Finally, as, by \eqref{CH2}, $f_0(u)=w-A^\beta u + \lambda u$,
the regularity properties proved above imply, by comparison,
\begin{equation}\label{asy:22}
  \| f_0(u) \|_{L^\infty(t,t+1;V_{S})}
   \le Q\big(\calF_0,\tau^{-1},(\alpha-S)^{-1}\big),
\end{equation}
for every $t\ge\tau>0$ and every $S\in[0,\alpha)$ (cf.
condition \eqref{f:22}). This concludes the proof of
Theorem~\ref{teo:rego2}. The proof of Theorem~\ref{teo:large2}
can be now completed
as in the case $\alpha+\beta\ge 1$,
namely one can see that the estimates obtained above
can be made uniform in time by restarting the clock
from the time $T_0$ needed for trajectory
bundles to enter the absorbing set $\calB_0$ and then
taking, e.g., $\tau=1$. We omit the details, which
are very similar to the case $\alpha+\beta = 1$.
We just observe (cf.~Remark~\ref{on:reg2}) that,
in order for $\calB_1$ to be a {\sl compact}\/
absorbing set, we need to fix $\sigma$ close enough
to $\alpha+2\beta$. In particular, it is essential here
that $\alpha+\beta$ is assumed {\sl strictly}\/
larger than $1/2$.

%%%%%%%%%%%%%%%%%%%%%%%%%%%%%%%%%%%%%%%%%%%%%%%%%%%%%%%%%%%%%%%%%%%%%%%%%%%%%%%

\section*{Acknowledgments}
M.G. is a member of Gruppo Nazionale per l'Ana\-li\-si Matematica, la Probabilit\`{a} e le loro Applicazioni (GNAMPA), Istituto Nazionale di Alta Matematica (INdAM). His research is part of the activities of ``Dipartimento di Eccellenza 2023--2027'' of Politecnico di Milano.
G.S.~has been partially supported by GNAMPA (Gruppo Nazionale per l'Analisi
Matematica, la Probabilit\`a e le loro Applicazioni) of INdAM (Istituto Nazionale di Alta Matematica).
Most of the results proved in this work have been developed while the authors
were visiting the Math Section of the ICTP -- Abdus Salam International Centre
for Theoretical Physics, within the ICTP-INdAM Collaborative Grants and Research
in Pairs 2026 project, whose support is gratefully acknowledged.

%%%%%%%%%%%%%%%%%%%%%%%%%%%%%%%%%%%%%%%%%%%%%%%%%%%%%%%%%%%%%%%%%%%%
%%%%%%%%%%%%%%%%%%%%%%% REFERENCES %%%%%%%%%%%%%%%%%%%%%%%%%%%%%%%%%

\end{document}